\newif\ifarxiv
\arxivtrue 
\ifarxiv
  \documentclass[11pt]{article}
  \usepackage{siam2article}
\else
  \documentclass[review,hidelinks,onefignum,onetabnum]{siamart250211}
\fi

\usepackage{graphicx}
\usepackage{subcaption}  
\usepackage{caption}     
\usepackage{tikz}
\usetikzlibrary{arrows.meta,calc,positioning,decorations.pathreplacing,backgrounds}

\usepackage{todonotes}
\usepackage{algorithm}
\usepackage{algorithmic}

\usepackage{lipsum}
\usepackage{amsfonts}
\usepackage{graphicx}
\usepackage{epstopdf}
\usepackage{algorithmic}
\usepackage{mathtools}
\ifpdf
  \DeclareGraphicsExtensions{.eps,.pdf,.png,.jpg}
\else
  \DeclareGraphicsExtensions{.eps}
\fi

\newsiamremark{remark}{Remark}
\newsiamremark{hypothesis}{Hypothesis}
\newsiamremark{assumption}{Assumption}

\newcommand{\E}{\mathbb{E}}
\newcommand{\ii}{{(i)}}
\newcommand{\Rr}{\mathbb{R}}

\newcommand{\Fro}{\mathrm{F}}

\newcommand{\F}{\mathcal{F}}

\newcommand{\TX}{\widetilde{X}}

\newcommand{\TZ}{\widetilde{Z}}

\newcommand{\TC}{\widetilde{C}}

\newcommand{\lb}{\lambda_1}
\newcommand{\lbm}{\lambda_n}
\newcommand{\bX}{\overline{X}}
\newcommand{\jj}{{(j)}}

\newcommand{\Epre}{E^\mathrm{pre}}
\newcommand{\cent}[2]{\Delta #1^{(#2)}}
\newcommand{\dx}[1]{\cent{x}{#1}}
\newcommand{\dy}[1]{\cent{y}{#1}}
\newcommand{\dX}[1]{\cent{X_k}{#1}}
\newcommand{\dz}[1]{\cent{\zeta_{k+1}}{#1}}

\definecolor{al}{rgb}{0.7,0.0,0.0}

\definecolor{jl}{rgb}{0,0,0.7}

\definecolor{cs}{rgb}{0.3,0,0.7}

\definecolor{sw}{rgb}{0,0.5,0.2}

\crefname{hypothesis}{Hypothesis}{Hypotheses}
\newsiamthm{claim}{Claim}
\newsiamremark{fact}{Fact}
\crefname{fact}{Fact}{Facts}

\headers{Ensemble Kalman Optimisation}{J.\ Latz, A.\ Leroy, C.\ Schillings, S.\ Weissmann}

\title{Ensemble Kalman Optimisation: Breaking the Subspace Property \thanks{\ifarxiv\else Submitted to the editors DATE.\fi
\funding{A.L. acknowledges support of a MAC-MIGS CDT Scholarship (EPSRC grant EP/S023291/1), the Luxembourg National Research Fund (FNR) (16978012) and the DAAD (57746808). C.S. acknowledges funding by the Deutsche Forschungsgemeinschaft (DFG, German Research Foundation) – CRC/TRR 388 ``Rough Analysis, Stochastic Dynamics and Related Fields“ – Project ID 516748464.
}}}

\author{Jonas Latz\thanks{Department of Mathematics, University of Manchester, UK. 
  (\email{jonas.latz@manchester.ac.uk}).}
\and Alix Leroy \thanks{Numerical Analysis and Applied Mathematics, KU Leuven, Belgium. 
  (\email{alix.leroy@kuleuven.be}).}
\and Claudia Schillings \thanks{Institute of Mathematics, FU Berlin, Germany. 
  (\email{c.schillings@fu-berlin.de}).}
  \and Simon Weissmann \thanks{Institute of Mathematics, University of Mannheim, Germany. (\email{simon.weissmann@uni-mannheim.de}).}}

\usepackage{amsopn}

\hypersetup{
	colorlinks,
	linkcolor=blue,
	citecolor=blue,
	urlcolor=blue,
}

\ifpdf
\hypersetup{
  pdftitle={Ensemble Kalman Optimisation: Breaking the Subspace Property by Randomisation},
  pdfauthor={J. Latz, A. Leroy, C. Schillings and S. Weissmann}
}
\fi

\begin{document}

\maketitle

\begin{abstract}
Ensemble Kalman Inversion is a derivative-free optimisation method, but its convergence is slow and limited to the subspace spanned by the initial ensemble. For strongly convex linear least-squares problems, we resolve this by designing an Ensemble Kalman Optimisation (EKO) method with linear convergence, obtained by projecting the particles onto a ball around an anchor particle in observation space, and adding noise to all particles but the anchor. To prove convergence, we show that the added noise provides a lower bound on the expected ensemble covariance, while the projection gives a pointwise upper bound on the covariance in observation space. Combining both bounds, we show that the expected squared residual of the anchor in observation space decays at a linear rate, which depends on the ensemble size, the parameter dimension, the conditioning of the problem and the method parameters (stepsize, noise level and projection radius). On a linear transport problem, EKO converges faster than the theoretical guarantee, and on a nonlinear Darcy flow problem it converges linearly with a decreasing noise schedule and an adaptive stepsize.
\end{abstract}



\section{Introduction}
Ensemble Kalman filters are traditionally used to blend a dynamical system with an observed signal \cite{Evensen2009}. Recently, they have also generated interest in derivative-free optimisation \cite{Iglesias_2013}. We consider the least-squares problem
\begin{align} \label{eq:lsq}
  \min_{x\in\Rr^n} \Phi(x), \qquad \Phi(x) := \tfrac12\|Bx-y\|^2,
\end{align}
with $B \in \Rr^{m \times n}$ and $y \in \Rr^m$. We work in the zeroth-order setting where $B$ is only accessible through forward evaluations of $x \mapsto Bx$, but adjoint evaluations $z \mapsto B^\top z$ are not possible. Such problems arise naturally when the model is, for instance, the output of a legacy solver or a black box model \cite{AudetHare2026}. These optimisation problems are motivated by linear inverse problems of the form $\hat y = Ax + \eta$ with mean-zero Gaussian noise $\eta \in \Rr^{m}$ with positive definite covariance $\Gamma$. We aim to recover the unknown $x$ from observations $\hat y$. We then obtain the least-squares problem \eqref{eq:lsq} by setting  $B:= \Gamma^{-1/2} A$ and $y:= \Gamma^{-1/2} \hat{y}$. 
Ensemble Kalman Inversion (EKI) is a  popular derivative-free approach to \eqref{eq:lsq}, originally derived from the Ensemble Kalman Filter (EnKF). EKI iteratively updates an ensemble of $J$ particles, where in practice $J$ is much smaller than the dimension $n$ of the parameter space. Each iteration thus requires only $J$ forward evaluations, which can be carried out in parallel \cite{EmerickReynolds2013}. Given an ensemble $X_k=(X_k^{(i)})_{i=1}^J$ of $J$ particles and stepsize $h>0$, EKI updates sequentially for $k = 1, \ldots, K$;
\begin{align} \label{eq:update_EKI}
     X_{k+1}^{(i)} =  X_k^{(i)} - h C(X_{k}) B^\top M(X_k) \bigl(B X_{k}^{(i)}- y \bigr),
\end{align}
where
\begin{align*} 
\bX_k &:= \frac{1}{J} \sum_{j=1}^J X_k^{(j)}, \quad
 C(X_k) := \frac{1}{J-1} \sum_{j=1}^J (X_k^\jj - \bX_k)(X_k^\jj - \bX_k)^\top,\\
    M(X_k) &:= (h B C(X_k)B^\top + I_m)^{-1},
\end{align*}
are ensemble mean, ensemble covariance, and the matrix $M(X_k)$ in the Kalman gain $C(X_k)B^\top M(X_k)$, respectively. Since $B$ is linear, EKI is a preconditioned gradient descent of the objective function $\Phi$: in the continuous-time limit, each particle follows the gradient flow of $\Phi$ preconditioned by the ensemble covariance \cite{SchillingStuart2017}. Note that $C(X_k)B^\top$ can be computed as the mixed covariance of $X_k$ and $BX_k$. Thus, no derivative information is required.

In \eqref{eq:update_EKI}, each step is preconditioned by the empirical covariance $C(X_k)$ of the ensemble itself, and this mechanism has two consequences: First, EKI is \emph{affine invariant}; the performance of the update does not depend on how ill-conditioned (anisotropic) a problem is \cite{GoodmanWeare2010}. Second, $C(X_k)$ is a sum of $J$ rank-one matrices built from deviations that sum to zero, and therefore has rank at most $J-1$. Since every increment in \eqref{eq:update_EKI} lies in the range of $C(X_k)$, all particles remain in the affine subspace spanned by the initial ensemble; this is the \emph{subspace property}. The main drawback of this mechanism is that EKI minimises $\Phi$ over the initial subspace, so that when $J < n$, the global minimiser is generally out of reach \cite{Iglesias_2013}. Additionally, as the particles converge to the same point, the ensemble collapses and the covariance tends to zero. The resulting convergence is only algebraic in continuous time \cite{BungertWacker2023,SchillingStuart2017}. Preserving the affine invariance usually implies conserving the subspace property. 

\subsection{Contributions and outline}
In this work, we break the subspace property  by adding noise to all but one of the particles. Specifically, we propose the \emph{Ensemble Kalman Optimisation (EKO) algorithm}, in which one particle of the ensemble, the \emph{anchor} ($i=1$), shall find the minimiser of \eqref{eq:lsq}, while the remaining particles explore the space. Each iteration consists of three steps:
\begin{itemize}
    \item[(i)] all particles of the current ensemble are updated by the EKI step~\eqref{eq:update_EKI},
    \item[(ii)] each non-anchored particle is projected onto a ball centred at the anchor if it is outside the ball, and \item[(iii)] Gaussian noise is added to all particles except the anchor. 
\end{itemize}
 The projection step (ii) keeps the particles close to the anchor, while the noise injection step (iii) breaks the subspace property. Those two steps are used in our analysis to ensure appropriate boundedness of the covariance $C(X_k)$ from above  and from below, respectively. Numerically, larger radii, for which the projection is inactive, converge faster (Subsection~\ref{sec:ratio_radius_experiment}). Assuming that $B^\top B$ is positive definite, we prove that the expected squared residual of the anchor in observation space decays at a linear rate. The rate is explicit and depends on the projection radius, the noise level, the stepsize, the problem dimension and the spectrum of $B$. It holds for every stepsize $h>0$, so no knowledge of the Lipschitz constant of $\nabla\Phi$ is required. The precise statement is given in Theorem~\ref{thm:cvg_it_descent_prop}.

The rest of this paper is organised as follows. In Subsection~\ref{Subs_related_works}, we review relevant literature on EKI and derivative-free optimisation. In Section~\ref{sec:EKO}, we introduce the algorithm rigorously and present the main result (Theorem~\ref{thm:cvg_it_descent_prop}). Section~\ref{sec:not_ass} sets out the notation and general lemmas on the covariance decomposition and noise moments. Section~\ref{sec:analysis} develops the results needed to prove the main theorem: we derive a lower bound on the expected covariance in Subsection~\ref{sec:lower_bound_exp}, and a conditional upper bound in Subsection~\ref{sec:upper_bound}, and combine them to prove our main result in Subsection~\ref{sec:EKO_convergence_proof}. In Section~\ref{sec:experimental_results}, we illustrate the convergence rate numerically on the linear transport equation, and show how it depends on the problem and algorithm's parameters. We also test the method in a nonlinear setting. Finally, we conclude by providing some avenues of research for future work in Section~\ref{sec:discussions_conclusions_EKO}. 

\subsection{Related works} \label{Subs_related_works} 
Since the seminal papers \cite{Iglesias_2013, SchillingStuart2017}, several variants of EKI have been proposed and analysed. We refer to \cite{ChadaChenSanzAlonso2021} for a unified treatment of iterative ensemble Kalman methods as derivative-free optimisers, and \cite{CalvelloReichStuart2025} for a broader survey. Amongst those, modifications of ensemble Kalman--type methods that explicitly break the subspace property include: Dropout EKI (DEKI) restricts each update to a random subset of coordinates \cite{DEKI}, localisation modifies the empirical covariance to suppress spurious correlations \cite{TongMorzfeld2023,HoutekamerMitchell2001} and additive inflation perturbs the ensemble \cite{ChadaTong2022}. 
Other approaches retain the affine invariance of EKI but change the subspace being searched, either by selecting it iteratively \cite{HarrisSchillings2025}, or exploiting subsampling techniques \cite{HanuLatzSchillings2023}. Covariance inflation can also be designed to retain the subspace property \cite{Anderson2007,HanuWeissmann2024,Weissmann_2022}. 

Outside of Ensemble Kalman methods, we refer to \cite{ConnScheinbergVicente2009,Larson_Menickelly_Wild_2019} for thorough treatments of derivative-free optimisation algorithms. Its main families include direct-search methods \cite{KoldaLewisTorczon2003}, model-based \cite{ConnScheinbergVicente2009}, randomised gradient-estimation \cite{Liu2020Primer}, and population-based methods such as evolutionary algorithms \cite{alma996042733502466}.

EKO enhances a degenerately preconditioned gradient flow by noise. Such combinations of random sampling and gradient flows are not novel: Gaussian smoothing approximates the gradient through convolution with a Gaussian kernel \cite{NesterovSpokoiny2017}. Randomised coordinate descent \cite{Nesterov2012} or the sketch and project approach \cite{GowerRichtarik2015,Hanzely2018SEGA} exploit randomly chosen coordinates or low-dimensional sketches of the problem, respectively. For linear problems, such methods converge linearly in expectation \cite{GowerRichtarik2015,Vershynin2018HighDimensionalP}.

\section{Ensemble Kalman Optimisation}
\label{sec:EKO}
\begin{figure}[t!]
\begin{tikzpicture}[
  x=1cm,y=1cm,
  font=\sffamily\footnotesize,
  line cap=round,line join=round,
  anchorDot/.style={circle,draw=black,fill=black,minimum size=6.4pt,inner sep=0pt},
  before/.style={circle,draw=black!35,fill=white,minimum size=5.0pt,inner sep=0pt,line width=.65pt},
  kalman/.style={circle,draw=black!82,fill=white,minimum size=6.0pt,inner sep=0pt,line width=.9pt},
  projected/.style={circle,draw=teal!65!black,fill=white,minimum size=6.0pt,inner sep=0pt,line width=.95pt},
  noisy/.style={circle,draw=teal!65!black,fill=teal!35,minimum size=6.0pt,inner sep=0pt,line width=.95pt},
  ball/.style={draw=black!50,densely dashed,line width=.75pt},
  rad/.style={draw=black!45,line width=.55pt},
  flow/.style={-{Latex[length=2.2mm,width=1.6mm]},draw=black!76,line width=.92pt},
  move/.style={-{Latex[length=1.7mm,width=1.2mm]},draw=black!78,line width=.92pt},
  projstep/.style={-{Latex[length=1.55mm,width=1.1mm]},draw=teal!65!black,line width=.95pt},
  noisestep/.style={-{Latex[length=1.55mm,width=1.1mm]},draw=teal!65!black,densely dotted,line width=1.02pt},
  title/.style={font=\sffamily\bfseries\small,align=center},
  statelabel/.style={font=\sffamily\footnotesize,fill=white,inner sep=1.4pt},
  legtext/.style={font=\sffamily\scriptsize,text=black!76,anchor=west,fill=white,inner sep=1pt}
]

\def\R{1.16}
\newcommand{\drawball}[1]{%
  \draw[ball] (#1) circle[radius=\R];%
  \draw[rad] (#1) -- ($(#1)+(50:\R)$);
  \node[font=\sffamily\scriptsize,fill=white,inner sep=.6pt,text=black!82]
    at ($(#1)+(50:0.58*\R)$) {$R$};%
}

\coordinate (A) at (2.0,1.95);
\coordinate (B) at (7.0,1.95);
\coordinate (C) at (12.0,1.95);

\node[title] at (2.0,4.28) {(a) Exploration};
\node[title] at (7.0,4.28) {(b) Kalman update + projection};
\node[title] at (12.0,4.28) {(c) Noise injection};
\node[statelabel] at (2.0,3.87) {$\widetilde X_k$};
\node[statelabel] at (7.0,3.87) {$\widetilde X_k\ \rightarrow\ X_k$};
\node[statelabel] at (12.0,3.87) {$X_k\ \rightarrow\ \widetilde X_{k+1}$};

\drawball{A}
\node[anchorDot] at (A) {};
\node[noisy] at ($(A)+(1.56,0.40)$) {};
\node[noisy] at ($(A)+(-1.40,-0.68)$) {};
\node[noisy] at ($(A)+(0.12,1.38)$) {};
\node[noisy] at ($(A)+(0.96,-0.88)$) {};
\node[noisy] at ($(A)+(-0.82,0.48)$) {};

\draw[flow] (3.85,1.95) -- (5.05,1.95);
\node[statelabel] at (4.45,2.31) {Kalman};
\draw[flow] (8.85,1.95) -- (10.05,1.95);
\node[statelabel] at (9.45,2.31) {noise};

\drawball{B}
\node[anchorDot] at (B) {};

\coordinate (g0) at ($(B)+(-0.45,0.35)$);
\coordinate (g1) at ($(B)+(1.08,1.04)$); 
\coordinate (g2) at ($(B)+(-1.95,-1.05)$);
\coordinate (g3) at ($(B)+(0.97,1.48)$); 
\coordinate (g4) at ($(B)+(1.55,-1.30)$);
\coordinate (g5) at ($(B)+(-0.20,1.39)$); 
\node[before] at (g0) {};
\node[before] at (g1) {};
\node[before] at (g2) {};
\node[before] at (g3) {};
\node[before] at (g4) {};
\node[before] at (g5) {};

\coordinate (k0) at ($(B)+(0.00,0.00)$);
\coordinate (k1) at ($(B)+(1.55,0.42)$);   
\coordinate (k2) at ($(B)+(-1.42,-0.64)$); 
\coordinate (k3) at ($(B)+(0.18,1.48)$);   
\coordinate (k4) at ($(B)+(1.02,-0.98)$);  
\coordinate (k5) at ($(B)+(-0.72,0.46)$);  
\draw[move] (g0) -- (k0);
\draw[move] (g1) -- (k1);
\draw[move] (g2) -- (k2);
\draw[move] (g3) -- (k3);
\draw[move] (g4) -- (k4);
\draw[move] (g5) -- (k5);
\node[kalman] at (k1) {};
\node[kalman] at (k2) {};
\node[kalman] at (k3) {};
\node[kalman] at (k4) {};
\node[kalman] at (k5) {};
\node[anchorDot] at (k0) {};

\coordinate (p1) at ($(B)+(1.08,0.29)$);
\coordinate (p2) at ($(B)+(-1.03,-0.47)$);
\coordinate (p3) at ($(B)+(0.10,1.03)$);
\coordinate (p4) at ($(B)+(0.78,-0.77)$);
\draw[projstep] (k1) -- (p1);
\draw[projstep] (k2) -- (p2);
\draw[projstep] (k3) -- (p3);
\draw[projstep] (k4) -- (p4);
\node[projected] at (p1) {};
\node[projected] at (p2) {};
\node[projected] at (p3) {};
\node[projected] at (p4) {};
\node[projected] at (k5) {};

\drawball{C}
\node[anchorDot] at (C) {};
\coordinate (cp1) at ($(C)+(1.08,0.29)$);
\coordinate (cp2) at ($(C)+(-1.03,-0.47)$);
\coordinate (cp3) at ($(C)+(0.10,1.03)$);
\coordinate (cp4) at ($(C)+(0.78,-0.77)$);
\coordinate (cp5) at ($(C)+(-0.72,0.46)$);
\node[projected,opacity=.35] at (cp1) {};
\node[projected,opacity=.35] at (cp2) {};
\node[projected,opacity=.35] at (cp3) {};
\node[projected,opacity=.35] at (cp4) {};
\node[projected,opacity=.35] at (cp5) {};
\coordinate (n1) at ($(cp1)-(0.33,0.24)$);
\coordinate (n2) at ($(cp2)+(-0.22,-0.30)$);
\coordinate (n3) at ($(cp3)+(0.18,0.28)$);
\coordinate (n4) at ($(cp4)+(0.28,-0.09)$);
\coordinate (n5) at ($(cp5)-(-0.26,0.22)$);
\draw[noisestep] (cp1) -- (n1);
\draw[noisestep] (cp2) -- (n2);
\draw[noisestep] (cp3) -- (n3);
\draw[noisestep] (cp4) -- (n4);
\draw[noisestep] (cp5) -- (n5);
\node[noisy] at (n1) {};
\node[noisy] at (n2) {};
\node[noisy] at (n3) {};
\node[noisy] at (n4) {};
\node[noisy] at (n5) {};

\draw[black!18,line width=.5pt] (0.55,-0.02) -- (13.45,-0.02);
\def\LXone{1.10}
\def\LXtwo{5.15}
\def\LXthree{9.25}
\def\LYone{-0.48}
\def\LYtwo{-0.95}
\node[anchorDot] at (\LXone,\LYone) {};
\node[legtext] at ($(\LXone,\LYone)+(0.22,0)$) {anchor};
\node[before] at (\LXtwo,\LYone) {};
\node[legtext] at ($(\LXtwo,\LYone)+(0.22,0)$) {before update};
\node[kalman] at (\LXthree,\LYone) {};
\node[legtext] at ($(\LXthree,\LYone)+(0.22,0)$) {after Kalman};
\node[projected] at (\LXone,\LYtwo) {};
\node[legtext] at ($(\LXone,\LYtwo)+(0.22,0)$) {after projection};
\node[noisy] at (\LXtwo,\LYtwo) {};
\node[legtext] at ($(\LXtwo,\LYtwo)+(0.22,0)$) {after noise};
\draw[projstep] (\LXthree-0.02,\LYtwo) -- ++(0.33,0);
\draw[noisestep] ($(\LXthree,\LYtwo)+(0.52,0)$) -- ++(0.33,0);
\node[legtext] at ($(\LXthree,\LYtwo)+(1.02,0)$) {update / perturbation step};
\end{tikzpicture}
\caption{Visualisation of the Ensemble Kalman Optimisation algorithm.}\label{fig:visualization}
\end{figure}
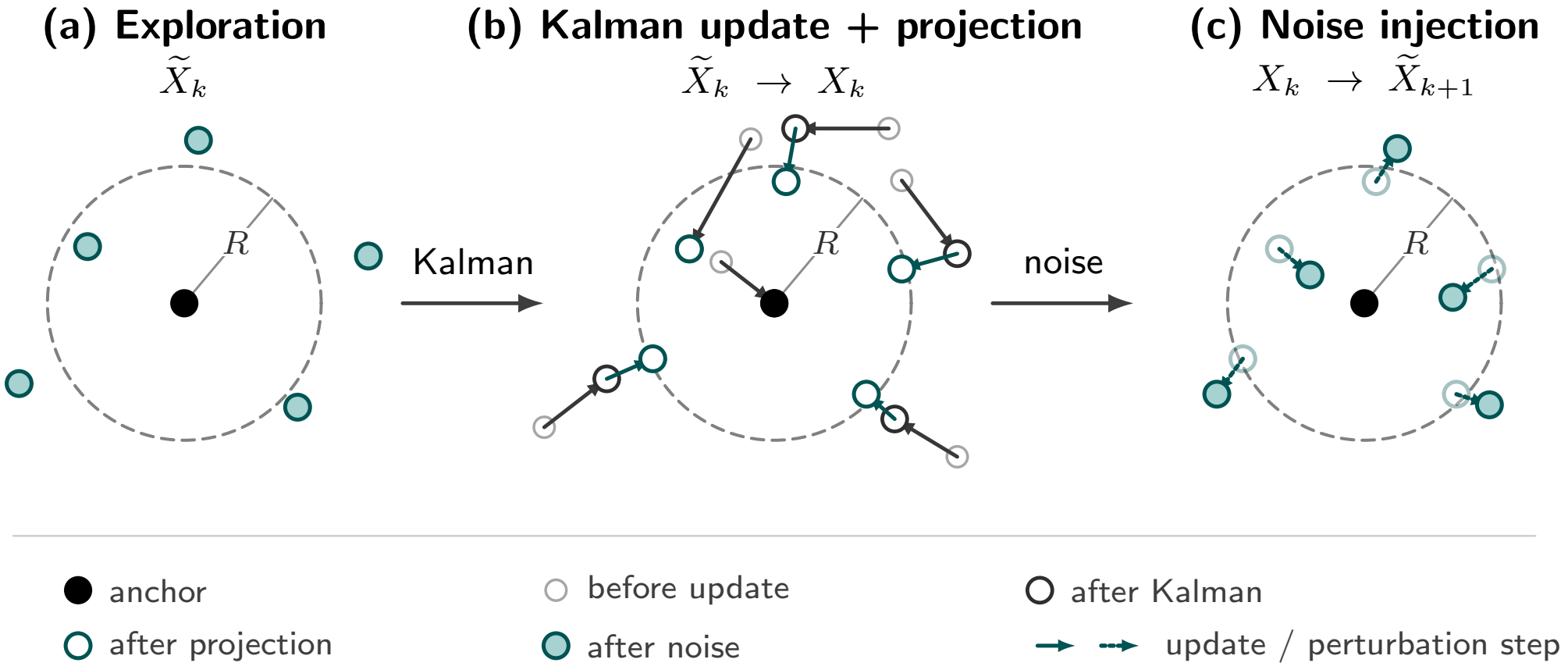

We now state the EKO algorithm and the main result of this work. Let the ensemble $ \breve X_k = (\breve X_k^{(i)}  )_{i=1}^J $ be the discrete-time process  of the deterministic ensemble Kalman update before noise injection, $ X_k = ( X_k^{(i)}  )_{i=1}^J $ the updated ensemble after the anchored centred projection, and $ \tilde X_k = ( \tilde X_k^{(i)}  )_{i=1}^J $ the ensemble after the full stochastic update. 
Given stepsize $h>0$, a projection radius $R>0$ and a noise level $\sigma>0$, EKO iterates as
\begin{align} \label{eq:update_EKO}
\begin{cases}
\breve X_k^{(i)}
=
\TX_k^{(i)} - h\, C(\TX_k)\, B^\top M(\TX_k)\,
   \bigl(B\TX_k^{(i)} -  y\bigr),
& \text{Kalman update}, \\[0.6em]
X_{k}^{(i)}
=
\breve X_k^{(1)} + \beta_k^{(i)}\bigl(\breve X_k^{(i)} - \breve X_k^{(1)}\bigr),
& \text{projection}, \\[0.6em]
\TX_{k+1}^{(i)}
=
X_{k}^{(i)} + \zeta_{k+1}^{(i)},
& \text{noise injection}.
\end{cases}
\end{align}
for $i=1,\dots, J$, where the anchor-centred projection is given by 
\[
        \beta_k^{(i)}
        := \begin{cases} 1 & , i=1,\\
         \min\Big\{
        1,R/\|B(\breve X_k^{(i)}- \breve X_k^{(1)})\|
        \Big\} & , i=2,\dots,J.
        \end{cases}
\]
The noise is defined by 
\begin{equation}\label{eq:noise_def}
\zeta_{k+1}^{(i)} := \sigma\,\varsigma_{k+1}^{(i)}\,(1-\delta_{1i}), \qquad i=1,\dots,J,
\end{equation}
where $\varsigma_{k+1}^{(i)} \sim \mathcal N(0,I_n)$, $i=2,\dots,J$, are i.i.d.\ Gaussian random vectors, independent across $i$ and $k$. Figure~\ref{fig:visualization} provides a visualisation of the update steps.

Throughout this work, we assume that $\Phi$ is strongly convex, that is:
\begin{assumption}[Forward operator non-degeneracy]
\label{ass:forward_operator}
The linear forward operator $B\in\mathbb{R}^{m\times n}$ satisfies $B^\top B \succeq \lb I_n $ for some constant $\lb:=\lambda_{\min}(B^\top B)>0$. All eigenvalues of $B^\top B$ are strictly positive and bounded below by $\lb$. We write $\lbm := \lambda_{\max}(B^\top B)$.
\end{assumption}
Where Assumption~\ref{ass:forward_operator} is not satisfied, we use Tikhonov regularisation. Tikhonov-regularised EKI (TEKI) has been widely discussed by several authors \cite{ChadaStuartTong,IglesiasYang2021,WeissmannChadaSchillingsTong2022}, as have more general regularisers \cite{Iglesias2016,Lee2021,ParzerScherzer2022,SchillingsStuart2018,Weissmann2026}.

We can now state our main result.
\begin{theorem}[Global convergence of the EKO algorithm~\eqref{eq:update_EKO}]\label{thm:cvg_it_descent_prop}
Let $\TX_{k}$ be given by the EKO update~\eqref{eq:update_EKO} and let $B$ satisfy Assumption~\ref{ass:forward_operator}. For $h>0$, $\sigma>0$ and $R>0$ define
\begin{equation}\label{eq:def_gamma_rate_short}
a := \lb c_0\sigma^2,\qquad
S := 4\bigl(R^4 + \lbm^2(n^2+2n)\sigma^4 + 4\lbm n c_0 R^2\sigma^2\bigr),\qquad
\gamma_h := 1-\frac{2ha^2}{a+2hS},
\end{equation}
where $c_0 := \tfrac{J-1}{J}$. Let $\tilde x := (B^\top B)^{-1}B^\top y$ and $\tilde y := B\tilde x$, then $0<\gamma_h<1$ for $h>0$ and
\begin{equation}\label{eq:ekf_reset_contraction_short}
\E\bigl[\|B\TX_{k+1}^{(1)}-\tilde y\|^2\bigr] \le \gamma_h\,\E\bigl[\|B\TX_{k}^{(1)}-\tilde y\|^2\bigr],\qquad k\ge 1,
\end{equation}
so that $\E[\|B\TX_{k}^{(1)}-\tilde y\|^2] \le \gamma_h^{k-1}\,\E[\|B\TX_{0}^{(1)}-\tilde y\|^2]$ for all $k\ge 1$.
\end{theorem}

\section{Notation and preliminaries}
\label{sec:not_ass}

To facilitate computations involving conditional expectations, we define the filtration
$\mathcal{F}_k = \sigma\big( \widetilde{X}_p^{(i)} : p \le k, \, i=1,\dots,J \big)$.
By construction, $X_k^{(i)}$ is $\mathcal F_k$-measurable, since it is obtained from
the ensemble $\widetilde X_k$ through the Kalman step and the projection
in~\eqref{eq:update_EKO}. All equalities and inequalities involving random quantities,  in particular those involving conditional expectations  with respect to $\mathcal F_k$, are understood to hold $\mathbb P$-almost surely. The noise $\zeta_{k+1}^{(i)}$ is independent of
$\mathcal F_k$, and hence also of $X_k^{(i)}$. In particular, since 
$\widetilde{X}_{k+1}^{(1)} = X_k^{(1)}$,
the first particle of the next iteration is already measurable with respect to $\mathcal{F}_k$. 
Throughout this work, $\langle \cdot, \cdot \rangle$ denotes the Euclidean inner product and $\|\cdot\|$ denotes the associated Euclidean norm. For matrices, $\|\cdot\|_\mathrm{op}$ denotes the spectral (operator) norm and $\|\cdot\|_{\mathrm F}$ denotes the Frobenius norm.

For symmetric matrices $P$ and $Q$, we write $P \preceq Q$,
if $Q - P$ is positive semi-definite.
Finally, for an ensemble $\{x^\jj\}_{j=1}^J \subset \Rr^n$ with empirical mean $\bar x$, we abbreviate the centred particles by
\begin{equation}\label{eq:centred}
  \dx{j} \coloneqq x^\jj - \bar x , \qquad j = 1,\dots,J.
\end{equation}
 The empirical covariance is then $C(x) = \frac{1}{J-1} \sum_{j=1}^J \dx{j} (\dx{j})^\top$, and for a second ensemble $\{y^\jj\}_{j=1}^J \subset \Rr^n$ with mean $\bar y$,
the empirical cross-covariance $C(x,y) = \frac{1}{J-1} \sum_{j=1}^J \dx{j}\ (\dy{j})^\top$, so that $C(x) = C(x,x)$ recovers the empirical covariance and $C(y,x) = C(x,y)^\top$.
We next collect preliminary results on the covariance decomposition and its moments in expectation, for the upper and lower bound developed in Section~\ref{sec:analysis}. 
First, we note that the covariance of the sum of the pre noise-injection ensemble and the noise ensemble, $\TX_{k+1} = X_k + \zeta_{k+1}$
of~\eqref{eq:update_EKO}, can be decomposed as
\begin{equation}\label{eq:cov_decomp_k}
C(\TX_{k+1}) = C(X_k) + C(\zeta_{k+1}) + C(X_k,\zeta_{k+1}) + C(\zeta_{k+1},X_k).
\end{equation} Then, we turn to quantifying the expectation of the moments of the noise covariance.
\begin{lemma}[Quantification of the Noise Covariance]
\label{lemma:covariance_computations_noise}
Let $(\zeta_k)_{k\ge1}$ be defined by \eqref{eq:noise_def}.
In expectation, we have
\begin{align} \label{eq:covariance_noise_result}
    \mathbb{E}\bigl[C(\zeta_{k+1})\bigr]
= \tau I_n,  \quad 
\text{with} \quad \tau:=\sigma^2 \Bigl(1-\frac{1}{J} \Bigr).
\end{align}
For each particle $i=1,\ldots,J,$ we have
\begin{align}\label{eq:noise_norm_2_particle}
  \E\bigl[\|\dz{i}\|^2\bigr] = n\,v_i,
 \qquad
  v_i :=
  \begin{cases}
    \sigma^2\,\frac{J-1}{J^2}, & i = 1,\\[1ex]
    \sigma^2\bigl(1-\frac{1}{J}-\frac{1}{J^2}\bigr), & i = 2,\dots,J.
  \end{cases}
\end{align}
Then, the second moment is

\begin{align} \label{eq:noise_norm_2}
  \tau_{2} := \frac{1}{J}  \sum_{i=1}^J \E\!\bigl[
\bigl\|\dz{i}\bigr\|^2
\bigr]= n \sigma^2 \frac{(J-1)^2}{J^2} ,
\end{align}
and the fourth moment is

\begin{align} \label{eq:noise_norm_4}
    \tau_{4}:= \sum_{i=1}^J \E\!\bigl[
\bigl\|\dz{i}\bigr\|^4
\bigr]= (n^2+2n)\sigma^4 \frac{(J-1) \bigl((J-1) + (J^2-J-1)^2\bigr)}{J^4}.
\end{align}
Moreover, the results also hold conditionally on $\F_k$. 
\end{lemma}

\begin{proof}
By \eqref{eq:noise_def}, the components $\zeta_{k+1,l}^\ii$, $i=2,\dots,J$,
$l=1,\dots,n$, are i.i.d.\ $N(0,\sigma^2)$, and $\zeta^{(1)}_{k+1} =0$. Each entry of $C(\zeta_{k+1})$ is a sum of products of centred noise components. For an off-diagonal entry $(l,p)$, $l\neq p$, the expectation vanishes as the two factors are independent centred variables. The diagonal entries are sums of squares, whose expectations are the variances
$v_i$, which do not depend on $l$. Because the first particle carries no noise, $v_1$ differs from $v_i$, $i\ge2$, and we compute them separately. For $i=1$, we have $ v_{1}= \operatorname{Var} (\bar{\zeta}_{k+1,l}) = \frac{J-1}{J^2} \sigma^2$, and for $i=2,\dots,J$,
\begin{equation*}
v_i = \text{Var}\Bigl(\frac{J-1}{J}\zeta^\ii_{k+1,l}
      -\frac1J\sum_{j=2,\,j\neq i}^J\zeta^{(j)}_{k+1,l}\Bigr)
    = \Bigl(\frac{J-1}{J}\Bigr)^2\sigma^2+\frac{J-2}{J^2}\sigma^2
    = \sigma^2\Bigl(1-\frac1J-\frac1{J^2}\Bigr).
\end{equation*}
Hence $ \sum_{i=1}^J v_{i} = v_1 + (J-1) v_i =\sigma^2 \frac{(J-1)^2}{J}$, and $
\E\bigl[C(\zeta_{k+1}) \bigr] 
    =\frac{1}{J-1} \sum_{i=1}^J v_i\, I_n= \tau I_n$.
Summing the component variances over $l$ gives $
\sum_{i=1}^{J} \E\!\bigl[
\bigl\|\dz{i}\bigr\|^2
\bigr] = n \sum_{i=1}^J v_i=n \sigma^2 \tfrac{(J-1)^2}{J}= J \tau_2$. For the fourth moments, we expand 
$ \|\dz{i}\|^4=\bigl(\sum_{l=1}^n(\zeta^\ii_{k+1,l}-\bar\zeta_{k+1,l})^2\bigr)^2$, and using Wick’s theorem for independent variables \cite[Section~2.3]{FassinoPistoneRogantin2019}, the expectation reads
\begin{align*}
\E\bigl[\|\dz{i}\|^4\bigr]
&= \sum_{l=1}^{n} \E\bigl[(\zeta_{k+1,l}^\ii-\bar\zeta_{k+1,l})^4\bigr]
 \\ &\quad + \sum_{l\neq m} \E\bigl[(\zeta_{k+1,l}^\ii-\bar\zeta_{k+1,l})^2
   (\zeta_{k+1,m}^\ii-\bar\zeta_{k+1,m})^2\bigr] \\
&= 3n\,v_i^2 + n(n-1)\,v_i^2 = (n^2+2n)\,v_i^2 .
\end{align*}
Summing over $i$ gives 
$ \sum_{i=1}^J \E[ \bigl\|\dz{i}\bigr\|^4 ] =\tau_4$. Finally, since $\zeta_{k+1}$ is independent of $\F_k$, conditioning on $\F_k$ leaves all expectations unchanged. 
\end{proof}

\section{Convergence analysis}
\label{sec:analysis}
Since the empirical covariance acts as a preconditioner of the residual, global convergence of EKO necessitates to control it in expectation.  A lower bound in expectation (Lemma~\ref{lem:cov_lower_bound}) shows that the
added noise prevents the ensemble from collapsing, which drives the decrement of
the residual. An upper bound on its second moment (Corollary~\ref{corr:upper_bound_secondorder}) controls how strongly large realisations of the covariance damp this decrease.
\subsection{Lower bound in expectation of the empirical covariance}
\label{sec:lower_bound_exp}

\begin{lemma}[Lower bound in expectation of the empirical covariance] \label{lem:cov_lower_bound}
Let $\TX_{k+1}$ be given by \eqref{eq:update_EKO}, then, for every $k\ge0$,
\begin{equation} \label{eq:cov_update_expectation}
\E [C(\TX_{k+1}) \mid \mathcal F_k] = C(X_k) +\tau I_n \succeq \tau I_n.
\end{equation}
Moreover, it holds $\E [\|C(\TX_{k+1}) \|_\Fro]  \;\ge\; \tau \sqrt{n}$.
\end{lemma}

\begin{proof}
We take the conditional expectations in \eqref{eq:cov_decomp_k} term by term. Since the pre-noise ensemble $X_k$ is $\F_k$-measurable, $\E[C(X_k)\mid \F_k ] =C(X_k)$. And since the noise $\zeta_{k+1}$ is independent of $\F_k$ and centred, the cross-covariance terms vanish; $\E[C(X_k,\zeta_{k+1})\mid \F_k ]  = \E[C(\zeta_{k+1},X_k)\mid \F_k ]=0 $. This proves the equality in \eqref{eq:cov_update_expectation}. The inequality
follows since $C(X_k)$, as a sum of outer products, is positive semidefinite. Next, Jensen's inequality yields
\begin{equation*}
\E \bigl[\|C(\TX_{k+1})\|_{\Fro} \bigm| \F_k \bigr] \ge 
\bigl\|\,\mathbb{E}[C(\widetilde X_{k+1})\mid \mathcal{F}_k]\,\bigr\|_{\Fro}
= \|C(X_k) + \tau I_n\|_\Fro,
\end{equation*}
since the Frobenius norm is convex. We may expand the Frobenius norm explicitly:
\begin{equation}\label{eq:inter_lower_bound}
\|C(X_k) + \tau I_n\|_{\Fro}^{2}
= \|C(X_k)\|_{\Fro}^{2} + \tau^{2} n + 2 \tau \operatorname{trace}(C(X_k))
\;\ge\; \tau^2 n,
\end{equation}
which implies $\|C(X_k) + \tau I_n\|_{\Fro} \;\ge\; \tau \sqrt{n}$ due to the positive semidefiniteness of $C(X_k)$. Taking expectation gives the lower bound.

\end{proof}

\subsection{Upper bound in expectation of the empirical covariance}
\label{sec:upper_bound}
\begin{lemma}[Conditional upper bound on the squared transformed covariance]\label{lem:conditional_cov_upperbound}
Let $\TX_{k+1}$ be given by \eqref{eq:update_EKO}, and let $ B $ satisfy Assumption~\ref{ass:forward_operator}. Then, for every $k\ge0$,
\begin{equation*}\label{eq:cond_upperbound}
\E \bigl[ \|BC(\TX_{k+1})B^\top \|^2_{\mathrm{op}} \bigm | \mathcal F_k \bigr] \leq 4 \bigl(\| B C(X_k) B^\top \|_{\mathrm{op}}^2 + \lbm^2 (n^2+2n) \sigma^4 + 4 \lbm \Epre_k n\sigma^2\bigr),
\end{equation*}
where $\Epre_k := \frac{1}{J}\sum_{i=1}^J \|B\,\dX{i}\|^2$ denotes the mean spread of the pre-noise ensemble $X_k$ in observation space. 
\end{lemma}
\begin{proof}
We employ the inequality $\|\sum_{i=1}^p A_i\|_{\mathrm{op}}^2 \le p\sum_{i=1}^p\|A_i\|_{\mathrm{op}}^2$, which follows
from the convexity of $\|\cdot\|_{\mathrm{op}}^2$ (Jensen's inequality) to \eqref{eq:cov_decomp_k}, and we obtain

\begin{align*}
  &\E\bigl[\|B C(\TX_{k+1}) B^\top\|_{\mathrm{op}}^2 \bigm| \F_k\bigr] \\
  &\quad\le 4\,\E\Bigl[\|B C(X_k) B^\top\|_{\mathrm{op}}^2 + \|B C(\zeta_{k+1}) B^\top\|_{\mathrm{op}}^2 \\
  &\qquad\qquad + \|B C(X_k,\zeta_{k+1}) B^\top\|_{\mathrm{op}}^2
   + \|B C(\zeta_{k+1},X_k) B^\top\|_{\mathrm{op}}^2 \,\Bigm|\, \F_k\Bigr].
\end{align*}
The noise term satisfies
\begin{align*}
    \E[\|C (\zeta_{k+1})\|_{\mathrm{op}}^2 \mid \F_k]&=\E \Biggl[ \Biggl\| \frac{1}{J-1} \sum_{i=1}^J (\dz{i})(\dz{i})^\top \Biggr\|_{\mathrm{op}}^2 \Biggm | \F_k \Biggr]\\
    &\le  \frac{J}{(J-1)^2} \sum_{i=1}^J \E[ \bigl\|(\dz{i})(\dz{i})^\top \bigr\|_{\mathrm{op}}^2 \mid \F_k]\\
    &= \frac{J}{(J-1)^2} \sum_{i=1}^J \E[ \bigl\|\dz{i}\bigr\|^4 \mid \F_k]\\
    &=(n^2+2n)\sigma^4 \frac{J-1 + (J^2-J-1)^2}{J^3 (J-1)}\leq (n^2+2 n)\sigma^4,
\end{align*}
where we used successively Jensen's inequality, the identity
$\|uw^\top\|_{\mathrm{op}} = \|u\|\,\|w\|$ for the outer product summands with $\dz{i}$ ;  the result~\eqref{eq:noise_norm_4},  and the inequality $ \frac{J-1 + (J^2-J-1)^2}{J^3 (J-1)} \le1$ for $J\geq2$. 
Since $\|B\|_{\mathrm{op}}^2 = \|B^\top\|_{\mathrm{op}}^2 = \lbm$ by definition of $\lbm$ ,
the submultiplicativity of the spectral norm gives $\|BCB^\top\|_{\mathrm{op}} \le \lbm\|C\|_{\mathrm{op}}$, hence
    \begin{align*}
       \E[ \| B C(\zeta_{k+1}) B^\top \|_{\mathrm{op}}^2  \mid \F_k ] \leq \lbm^2 \E \bigl[ \| C (\zeta_{k+1}) \|_{\mathrm{op}}^2 \mid \F_k \bigr] \leq \lbm^2 \left(n^2 + 2n \right) \sigma^4.
    \end{align*}
The cross-covariance term then satisfies
\begin{align*}
  \E\bigl[\|B C(\zeta_{k+1},X_k) B^\top\|_{\mathrm{op}}^2 \bigm| \F_k\bigr] &= \frac{1}{(J-1)^2}
     \E\biggl[\Bigl\|\sum_{i=1}^J B \dX{i}  \bigl(\dz{i}\bigr)^\top B^\top
     \Bigr\|^2_{\mathrm{op}} \biggm| \F_k\biggr]\\
  &\le \frac{J\lbm n\sigma^2}{(J-1)^2}
     \biggl(\frac{J-1}{J^2}\bigl\|B\,\dX{1}\bigr\|^2 \\
  &\qquad + \Bigl(1-\tfrac{1}{J}-\tfrac{1}{J^2}\Bigr)
     \sum_{i=2}^J \bigl\|B\,\dX{i}\bigr\|^2\biggr),
\end{align*}
where we used Jensen's inequality, the rank-one identity with $u = B\,\dX{i}$ and
$w = B\,\dz{i}$, the bound $\|B\,\dz{i}\|^2 \le \lbm\,\|\dz{i}\|^2$, and the fact that
the pre-noise ensemble $X_k$ is $\F_k$-measurable, so that $\|B\,\dX{i}\|^2$ can be
taken out of the conditional expectation. Separating the anchor $i=1$ from the
remaining particles, we then used~\eqref{eq:noise_norm_2_particle}. Recalling the definition of $\Epre_k$, both sums are controlled by
\begin{equation*}
  \sum_{i=2}^J \bigl\|B\,\dX{i}\bigr\|^2 \le J\Epre_k
  \qquad\text{and}\qquad
  \bigl\|B\,\dX{1}\bigr\|^2 \le J\Epre_k ,
\end{equation*}
since each is a sub-sum of $J\Epre_k$. Inserting these results in the cross-covariance upper bound, we have
\begin{align*}
    \E[\|BC(\zeta_{k+1},X_k) B^\top\|_{\mathrm{op}}^2 \mid \F_k]   &\le  \frac{\Epre_k J \lbm}{(J-1)^2} \Bigl( n\sigma^2 J\frac{J-1}{J^2}   + n \sigma^2 J\Bigl( 1-\frac{1}{J}-\frac{1}{J^2}\Bigr) \Bigr)\\
    &\le \frac{J^2-2}{(J-1)^2}  \Epre_k  n \lbm \sigma^2 \le 2 \Epre_k  n \lbm \sigma^2,
\end{align*}
where we used that $\frac{J^2-2}{(J-1)^2} \leq 2$ since $2(J-1)^2-(J^2-2)=(J-2)^2\geq 0$ for $J\neq1$. 
Since $B C(\zeta_{k+1},X_k) B^\top = \bigl(B C(X_k,\zeta_{k+1}) B^\top\bigr)^\top$,
the second cross-covariance term satisfies the same bound. Moreover,
$\|BC(X_k)B^\top\|_{\mathrm{op}}^2$ is $\F_k$-measurable. Inserting these bounds into the first
estimate gives the claim.
\end{proof}
The anchor-centred projection immediately provides a simple geometric control of the spread in observation space. 

\begin{lemma}[Uniform pre-noise spread]\label{lem:inter_upper_bound}
Let $\TX_{k+1}$ be given by the update~\eqref{eq:update_EKO} and let $ B $ satisfy Assumption~\ref{ass:forward_operator}. Then, for every $k\ge0$, $\|B  C(X_k) B^\top\|_{\Fro} \le R^2$, almost surely.
\end{lemma}
\begin{proof}
    First note, by construction, 
    $\|B(X_{k}^{(i)}-X_{k}^{(1)})\|\le R,$ for $i=1,\dots,J$.
Recall that the empirical covariance in the observation space is
\[
        B C(X_k) B^\top
        =
        \frac1{J-1}\sum_{i=1}^J
        (BX_{k}^{(i)}-B\bX_k)(BX_{k}^{(i)}-B \bX_k)^\top .
\]
Using the variance-minimising property of the empirical mean gives,
\[
        \sum_{i=1}^J\|BX_{k}^{(i)}-B \bX_k\|^2
        \le
        \sum_{i=1}^J\|BX_{k}^{(i)}-BX_{k}^{(1)}\|^2
        \le (J-1)R^2
\]
and, therefore,
\[
        \operatorname{tr}(B C(X_k) B^\top)
        =
        \frac1{J-1}\sum_{i=1}^J\|BX_{k}^{(i)}-B \bX_k\|^2
        \le
       R^2.
\]
Due to \(B C( X_k )B^\top\succeq0\), we conclude with
\[
        \|B C(X_k) B^\top\|_{\Fro}
        \le
        \operatorname{tr}(B  C(X_k) B^\top)
        \le R^2
\]
\end{proof}
The almost-sure geometric bound of Lemma~\ref{lem:inter_upper_bound} provides uniform control of the deterministic covariance $C(X_k)$ in observation space for the EKO scheme. Combining this pointwise estimate with the general conditional upper bound from Lemma~\ref{lem:conditional_cov_upperbound} yields an explicit bound on the squared covariance of the ensemble. 

\begin{corollary}[Bound on the squared covariance in observation space]
\label{corr:upper_bound_secondorder}
Let $\TX_{k+1}$ be given by the update~\eqref{eq:update_EKO} and let $ B $ satisfy Assumption~\ref{ass:forward_operator}. For all $k\ge 0$,
\begin{align} \label{eq:upperbound}
    \E \bigl[ \|B C(\TX_{k+1}) B^\top\|_{\mathrm{op}}^2 \mid \mathcal F_k\bigr]
    \le
    4 \bigl(
       R^4
        + \lbm^2 (n^2 + 2n ) \sigma^4
        + 4 \lbm n c_0 R^2 \sigma^2
    \bigr).
\end{align}
\end{corollary}

\begin{proof}
By Lemma~\ref{lem:inter_upper_bound}, we have $
    \|B C(X_k) B^\top \|_{\mathrm{op}}^2
    \leq
    \|B C(X_k) B^\top \|_\Fro^2
    \leq
    R^4$, almost surely. Moreover, by definition of the pre–update mean spread in observation space,
\begin{align*}
    \Epre_k
    = \frac{J-1}{J}\, \operatorname{tr}\bigl( B C(X_k) B^\top\bigr),
\end{align*}
so that $\Epre_k \le c_0 R^2$ almost surely. Inserting these bounds into the
conditional covariance estimate of Lemma~\ref{lem:conditional_cov_upperbound}.
\end{proof}

\subsection{Proof of Theorem~\ref{thm:cvg_it_descent_prop}} \label{sec:EKO_convergence_proof}

By Assumption~\ref{ass:forward_operator}, $\tilde{x}$ is the unique minimiser of \eqref{eq:lsq}. Additionally, by definition of the anchor-centred projection, $X_{k}^{(1)}=\breve X_k^{(1)}$. Since the first particle is not perturbed, it holds $\TX_{k+1}^{(1)}=X_{k}^{(1)}=\breve X_k^{(1)}$, and using the update equation~\eqref{eq:update_EKO} for $i=1$,
\[
        X_k^{(1)}
        =
        \TX_k^{(1)}
        -
        h C(\TX_k)B^\top
        (I+hBC(\TX_k)B^\top)^{-1}
        (B\TX_k^{(1)}-y).
\]
To simplify notation, we set $\TC_k := C(\TX_k)$. The residual at iteration $k$ is defined by $r_k = \TX^{(1)}_k-\tilde x$, and the least-square residual $e = y - \tilde y$, such that $B \TX^{(1)}_k - y = B r_k - e$. Writing $D_k := B\TC_kB^\top$, we obtain
\[
    Br_{k+1}=(I+h D_k)^{-1}Br_k,
\]
as $B^\top e=0$, hence $D_k e=0$ and $(I+hD_k)^{-1}e=e$, and $I-hD_k(I+hD_k)^{-1}=(I+hD_k)^{-1}$. Since $BC(\widetilde X_k)B^\top\succeq 0$, the matrix $I+hBC(\widetilde X_k)B^\top$ is
positive definite for every $h>0$.

\textbf{Step 1:} We first establish a resolvent inequality. For any symmetric positive semidefinite matrix $D$,
\[
    (I+hD)^2 = I+2hD+h^2D^2 \succeq I+2hD.
\]
Inversion reverses the order,
\[
    (I+hD)^{-2}
    \preceq
    (I+2hD)^{-1},
\]
which implies
\[
    I-(I+hD)^{-2}\succeq I-(I+2hD)^{-1}= 2hD(I+2hD)^{-1}\succeq \frac{2h}{1+2h\|D\|_{\mathrm{op}}}D,
\]
where the final inequality follows from the spectral decomposition of $D$. \\Since $\|Br_{k+1}\|^2=\langle Br_k,(I+hD_k)^{-2}Br_k\rangle=\|Br_k\|^2-\langle Br_k,[I-(I+hD_k)^{-2}]Br_k\rangle$, applying this inequality with $D_k=BC(\widetilde X_k)B^\top$ gives
\[
    \|Br_{k+1}\|^2 \le \|Br_k\|^2 - 2h\frac{(Br_k)^\top B\widetilde C_kB^\top Br_k} {1+2h\|B\widetilde C_k B^\top\|_{\mathrm{op}}}.
\]

\textbf{Step 2:} Fix $k\ge 1$ and condition on $\mathcal F_{k-1}$. We need $k\ge1$ because Lemma~\ref{lem:cov_lower_bound} applies to $\TC_k$ only if $\TX_k$ was obtained by a noise injection, which is not the case for $\TX_0$. Our aim is to lower bound 
\[ \mathbb E\Big[\frac{(Br_k)^\top B\widetilde C_k B^\top Br_k} {1+2h\|B\widetilde C_k B^\top\|_{\mathrm{op}}}\mid \mathcal F_{k-1}\Big]\]
The vector $r_k$ is $\mathcal F_{k-1}$-measurable and recall, by Lemma~\ref{lem:cov_lower_bound},
\[
    \mathbb E[B\widetilde C_k B^\top \mid\mathcal F_{k-1}] \succeq c_0\sigma^2B B^\top.
\]
Since $Br_k\in\operatorname{Im}(B)$ and the nonzero eigenvalues of $BB^\top$ are bounded below by $\lb $, it follows that
\begin{equation}\label{eq:first_order_lower}
\mathbb E[(Br_k)^\top B\widetilde C_k B^\top Br_k \mid\mathcal F_{k-1}] \ge \lb c_0\sigma^2\|Br_k\|^2=:a\|Br_k\|^2.
\end{equation}
On the other side, Corollary~\ref{corr:upper_bound_secondorder} provides
\[
    \mathbb E[\|B\widetilde C_kB^\top \|_{\mathrm{op}}^2 \mid\mathcal F_{k-1}] \le 4 (R^4 +\lbm ^2(n^2+2n)\sigma^4 +4\lbm  n c_0R^2\sigma^2) =:S.
\]
On the event $\{Br_k\ne0\}\in\mathcal F_{k-1}$, define
\[
    Z_k:=\mathbf{1}_{\{Br_k\ne0\}} \frac{(Br_k)^\top B\widetilde C_k B^\top B  r_k}{\|Br_k\|^2}.
\]
Then $0\le Z_k\le \|B\widetilde C_k B^\top \|_{\mathrm{op}}$ almost surely and
\[
    \mathbb E[Z_k\mid\mathcal F_{k-1}] \ge a \mathbf{1}_{\{Br_k\ne0\}},
    \qquad
    \mathbb E[\|B\widetilde C_k B^\top \|_{\mathrm{op}}^2\mid\mathcal F_{k-1}]
    \le S.
\]
By conditional Hölder's inequality,
\[
    \mathbb E[Z_k\mid\mathcal F_{k-1}]^2\le \mathbb E\Big[ \frac{Z_k}{1+2h\|B\widetilde C_k B^\top \|_{\mathrm{op}}} \mid\mathcal F_{k-1} \Big] \mathbb E\Big[ Z_k(1+2h\|B\widetilde C_k B^\top \|_{\mathrm{op}})\mid \mathcal F_{k-1} \Big].
\]
Since $Z_k\|B\widetilde C_k B^\top \|_{\mathrm{op}}\le \|B\widetilde C_k B^\top \|_{\mathrm{op}}^2$ almost surely, we have
\[
    \mathbb E[ Z_k(1+2h\|B\widetilde C_k B^\top \|_{\mathrm{op}})\mid\mathcal F_{k-1}]\le \mathbb E[Z_k\mid\mathcal F_{k-1}] +2hS.
\]
Consequently,
\[
    \mathbb E\Big[\frac{Z_k}{1+2h\|B\widetilde C_k B^\top \|_{\mathrm{op}}}\mid \mathcal F_{k-1} \Big]\ge \frac{ \mathbb E[Z_k\mid\mathcal F_{k-1}]^2 }{ \mathbb E[Z_k\mid\mathcal F_{k-1}] +2hS }\ge
    \frac{a^2}{a+2hS} \mathbf{1}_{\{Br_k\ne0\}},
\]
where the last inequality uses the monotonicity
of $q\mapsto q^2/(q+2hS)$ on $[0,\infty)$. We therefore obtain
\begin{align*}
    \mathbb E[\|Br_{k+1}\|^2 \mid\mathcal F_{k-1}] &\le \|Br_k\|^2 -2h\|Br_k\|^2 \mathbb E\Big[ \frac{Z_k}{1+2h\|B\widetilde C_k B^\top \|_{\mathrm{op}}} \mid\mathcal F_{k-1} \Big]\\ &\le \Big(1-\frac{2ha^2}{a+2hS} \Big)\|Br_k\|^2 = \gamma_h\|Br_k\|^2
\end{align*}
almost surely on $\omega\in\{Br_k\ne 0\}$, with $\gamma_h$ as in \eqref{eq:def_gamma_rate_short}. The same inequality also holds on the event $\{Br_k=0\}$, since in this case $Br_{k+1}=0$.

\textbf{Step 3:} It remains to verify that $\gamma_h\in(0,1)$. 

Since $\lb\le\lbm$ and $c_0<1$, we have $a^2=\lb^2c_0^2\sigma^4\le 4\lbm^2(n^2+2n)\sigma^4\le S$. Hence, for every $h>0$,
\[
    0< \frac{2ha^2}{a+2hS} < \frac{a^2}{S} \le1.
\]
Hence $0<\gamma_h<1$. Taking expectations and applying the tower property yields
\[
    \mathbb E\|B r_{k+1}\|^2 \le \gamma_h\mathbb E\|B r_k\|^2, \qquad k\ge1.
\]
Iterating this inequality gives
\[
    \mathbb E\|B r_k\|^2 \le \gamma_h^{k-1}\mathbb E\|B r_1\|^2.
\]
Finally, since $D_0\succeq0$, $\|B r_1\| = \|(I+hD_0)^{-1}Br_0\| \le\|B r_0\|$ almost surely, and therefore,
\[
    \mathbb E\|B r_k\|^2 \le \gamma_h^{k-1}\mathbb E\|B r_0\|^2,
\]
which completes the proof.

 \subsection{Discussion of the convergence rate}\label{sec:discussions_theorem}
An important consequence is that the contraction holds for arbitrary stepsizes $h>0$, noise $\sigma$, and projection radius $R$. In particular, no knowledge of the Lipschitz constant of the objective gradient is required to guarantee convergence. The contraction factor
\[
    \gamma_h =1-\frac{2ha^2}{a+2hS}
\]
is strictly decreasing in $h$. For large stepsizes, the rate saturates at
\[
    \lim_{h\to\infty}\gamma_h =1-\frac{a^2}{S}<1.
\]
In contrast to explicit gradient descent, which requires a stepsize restriction depending on the largest eigenvalue of $B^\top B$, EKO is therefore globally linearly convergent for every $h>0$.

The quantity $a^2/S$ determines the maximal
guaranteed contraction gain. Introducing
\[
    \kappa:=\frac{\lbm }{\lb },
    \qquad
    \rho:=\frac{R^2}{n\lbm \sigma^2},
\]
we obtain
\[
    \frac{a^2}{S} = \frac{c_0^2}{ 4 \kappa^2n^2 (\rho^2+4c_0\rho+1+2/n) }.
\]
In particular, if the projection radius satisfies $R^2\le n\lbm \sigma^2$, then
\[
    \frac{a^2}{S} \ge \frac{c_0^2}{\kappa^2(24 n^2+8n)}.
\]
For $h\ge a/(2S)$, this yields
\[
    \gamma_h \le 1-\frac{c_0^2}{2\kappa^2(24n^2+8n)}.
\]
Although conservative, this estimate quantifies
the dependence on conditioning and dimension
without imposing an upper restriction on the stepsize. 
\paragraph{Dependence on $h \sigma^2$}
To see how $h$ and $\sigma$ enter separately, set $x := 2hS/a$. Then
\begin{equation}\label{eq:gamma_xform}
\gamma_h = 1-\frac{a^2}{S}\,\frac{x}{1+x},
\qquad
x = \frac{8n^2\kappa\lbm\,(\rho^2+4c_0\rho+1+2/n)}{c_0}\,h\sigma^2 .
\end{equation}
The first factor, $a^2/S$, depends on $\sigma$ and $R$ only through $\rho$ and sets the best achievable rate. The second factor, $x/(1+x)$, increases from $0$ to $1$ as $x$ grows. Hence, for fixed $\rho$, the rate depends on $h$ and $\sigma$ only through the product $h\sigma^2$: it improves monotonically with $h\sigma^2$ and saturates at $1-a^2/S$. 

\paragraph{Dependence on $\rho$}
In the large stepsize limit, the contraction rate improves as \( \rho \) decreases. The fastest theoretical convergence is achieved in the limit
\begin{align}\label{eq:rate_saturation}
\lim_{\rho\to0}\,\lim_{h\to\infty}\gamma_h = 1-\frac{c_0^2}{4\kappa^2(n^2+2n)},
\end{align}
corresponding to large noise relative to the projection radius. This limit is not the best choice in practice; it is an artefact of how the lower and upper bounds are built. Indeed, the covariance satisfies 
\begin{equation}\label{eq:lower_bound_obs_space}
\E\bigl[BC(\TX_{k+1})B^\top \mid \F_k\bigr] = BC(X_k)B^\top + \tau BB^\top,
\end{equation}
and the lower bound of Lemma~\ref{lem:cov_lower_bound} discards the spread term $BC(X_k)B^\top$, which grows with $R$. Hence $R$ enters the analysis only through the upper bound of Corollary~\ref{corr:upper_bound_secondorder}, where it can only increase $\gamma_h$, whereas in practice a larger spread also accelerates the decrease.

We can analyse the theoretically recommended set-up by looking at the regime $R\to0$, in which the projection collapses all particles onto the anchor, so that the Kalman updates of the particles $i\ge 2$ are discarded, and the remaining particles are then perturbed with noise. Since
$\E[C(\TX_{k+1})\mid\F_k]=c_0\sigma^2 I$, the lower bound~\eqref{eq:cov_update_expectation} of Lemma~\ref{lem:cov_lower_bound} holds with equality, which explains why the lower bound is tight in this regime. We implement this variant as the Reset EKO in Section~\ref{sec:ratio_radius_experiment}. In the limit where $R \to \infty$, we have $\beta_k^{(i)} \to 1$ for all $i$, and the update \eqref{eq:update_EKO} simplifies to steps (i) and (iii). The lower bound~\eqref{eq:cov_update_expectation} is very loose, as the discarded spread term dominates the noise term there, and $a^2/S\to0$, so that $\gamma_h\to1$. This non-projected variant has been studied in \cite[Chapter~4]{Leroy2026thesis}, where it is shown that despite the lack of an almost-sure bound on the covariance norm, the expected spread converges to a fixed point under a condition on $h$ and $\sigma$ \cite[Lemma~4.4]{Leroy2026thesis} and the theorem gives error decrease without a rate \cite[Theorem~4.1]{Leroy2026thesis}. We compare the Reset EKO ($R\to 0$), EKO and the unprojected EKO ($R\to \infty$) in Section~\ref{sec:ratio_radius_experiment}.

\subsection{Affine invariance}
\label{sec:affine_invariance}
\begin{definition}[Affine invariance]\label{def:affine_invariance}
Let $T \in \Rr^{n\times n}$ be invertible and $b \in \Rr^n$, and consider
\eqref{eq:lsq} in the coordinates $z = Tx + b$, with forward operator
$B_z := BT^{-1}$ and data $ y_z :=  y + BT^{-1}b$. Let $\TZ_{k+1}$ be the
update \eqref{eq:update_EKO} applied in these coordinates to
$\TZ_k := T\TX_k + b$ (particle-wise). The update is \emph{affine invariant} if, 
for all such $T$ and $b$, $\TZ_{k+1}$ has the same law as $T\TX_{k+1} + b$.
\end{definition}
For EKI, under the change of coordinates, the ensemble covariance transforms as $C \mapsto TCT^\top$ while the gradient transforms as $\nabla\Phi \mapsto T^{-\top}\nabla\Phi$, so the factors cancel and each increment is simply mapped by $T$. In EKO, the added isotropic noise breaks this property and the rate~\eqref{eq:def_gamma_rate_short} depends on the conditioning of the problem. Restoring the invariance would require noise with covariance
$\Gamma_x := (B^\top B)^{-1}$, by replacing \eqref{eq:noise_def} with
\begin{equation}\label{eq:noise_partial_ai}
  \zeta_{k+1}^{(i)} := \sigma\,\Gamma_x^{1/2}\varsigma_{k+1}^{(i)}\,(1-\delta_{1i}),
  \qquad i = 1,\dots,J.
\end{equation}
However, approximating $(B^\top B) ^{-1}$ to generate this noise defeats the purpose of establishing a derivative-free method.  Instead we can recover part of the affine invariance structure by exploiting two particles along the last anchor steps. We keep the noise \eqref{eq:noise_def} for all particles except $i=2,3$, for which we set
\[
\zeta^{(i)}_{k+1}=\sigma\, \varsigma^{(i)}_{k+1}\,\frac{d_{i-1}}{\|Bd_{i-1}\|}, \quad d_1=X^{(1)}_k-X^{(1)}_{k-1}, \quad d_2=X^{(1)}_{k-1}-X^{(1)}_{k-2},\]
where, for these two particles, $\varsigma^{(i)}_{k+1}\sim\mathcal N(0,1)$ is scalar. The resulting step-direction part on these particles is affine invariant and no extra solves are required. We evaluate its performance alongside DEKI in Section~\ref{sec:DEKI}.

\section{Numerical Results}
\label{sec:experimental_results}
\subsection{Linear transport equation}
We test the methods in a problem where we solve the PDE
\[\partial_t u + c\,\partial_x u = 0, \qquad u(0,\cdot)=u_0, \] on the periodic interval
$\mathcal{D}=[0,1]$ whose solution $u(t,\xi)=u_0(\xi-ct)$ is the initial profile shifted by $ct$. The speed $c$ is drawn once from $\mathcal U(0.2,0.8)$ and then kept
fixed. We discretise $u_0$ on a uniform grid of width $\Delta x=1/n$, $x\in\Rr^n$, and observe the solution at time $T=1$ at $m<n$ equispaced points $\xi_i=i/m$. The forward operator $A\in\Rr^{m\times n}$ maps $u_0$ to the solution at the observation points $\xi_i$, computed with a semi-Lagrangian scheme with periodic linear interpolation; further implementation details can be found in the code~\cite{LatzLeroySchillingsWeissmann2026code}. We draw the ground truth $x^\dagger\sim\mathcal N(0,C_0)$, with
$C_0=(\nu_0^2\Delta x)^{-1}I_n$ and $\nu_0=0.1$ (standard deviation
$\approx110$ per entry for $n=120$), and generate $\hat y=Ax^\dagger+\eta$,
$\eta\sim\mathcal N(0,\Gamma)$, $\Gamma=\sigma_{\mathrm{obs}}^2 I_m$. In line with Assumption \ref{ass:forward_operator}, we solve the Tikhonov regularised problem 
\[
\min_{x\in\Rr^n}\ \|\Gamma^{-1/2}(Ax-\hat y)\|^2+\alpha\,\|C_0^{-1/2}x\|^2,
\]
where $\alpha$ is the regularisation parameter. We choose $\alpha$ by the discrepancy principle, $\|\Gamma^{-1/2}(Ax_{\mathrm{MAP}}-\hat y)\|^2\approx m$, so that the data are fitted up to the noise level. The resulting minimiser $x_{\mathrm{MAP}}$ is the maximum a posteriori estimator for the Gaussian prior $x\sim\mathcal N(0,\alpha^{-1}C_0)$. This is problem~\eqref{eq:lsq} with
\[
B=\begin{pmatrix}\Gamma^{-1/2}A\\ \sqrt{\alpha}\,C_0^{-1/2}\end{pmatrix},\qquad
\hat z=\begin{pmatrix}\Gamma^{-1/2} \hat y\\ 0\end{pmatrix}.
\]
The estimator $x_{\mathrm{MAP}}$ is computed exactly from $B^\top Bx=B^\top\hat z$. We assess accuracy through the loss $\Phi(x)=\tfrac12\|Bx-\hat z\|^2$ and report the relative loss and parameter error
\begin{align*}
\ell_{\mathrm{MAP}}(x)=\frac{\Phi(x)-\Phi(x_{\mathrm{MAP}})}{\Phi(x_{\mathrm{MAP}})},
\qquad
\ell_x(x)=\frac{\|x-x_{\mathrm{MAP}}\|}{\|x_{\mathrm{MAP}}\|},
\end{align*}
using the ensemble mean $\bar X_k$ for EKI and the anchor $\Tilde{X}_k^{(1)}$ for EKO. We estimate the empirical rate $\tilde\gamma$ by a least-squares fit of $\log \ell_{\mathrm{MAP}}(\TX_k^{(1)}) \approx c - \tilde\gamma k$ over the last $3000$ iterations when available, averaged over the runs. A larger $\tilde\gamma$ means faster convergence, and $\tilde\gamma$ is comparable to $-\log\gamma_h\approx 1-\gamma_h$.We also track the trace of the covariance $C$ and its effective rank
\begin{align*}
    \text{eff}_\text{rank} =  \frac{\text{trace}( C )^2}{\text{trace}( C^2 )},
\end{align*}
 which recovers the true rank when the nonzero eigenvalues coincide and measures the effective dimensionality explored.

\subsubsection{EKO converges at the predicted rate}
\begin{figure}[h!]
    \centering
    \begin{subfigure}[b]{0.45\textwidth}
        \centering
        \includegraphics[width=\textwidth]{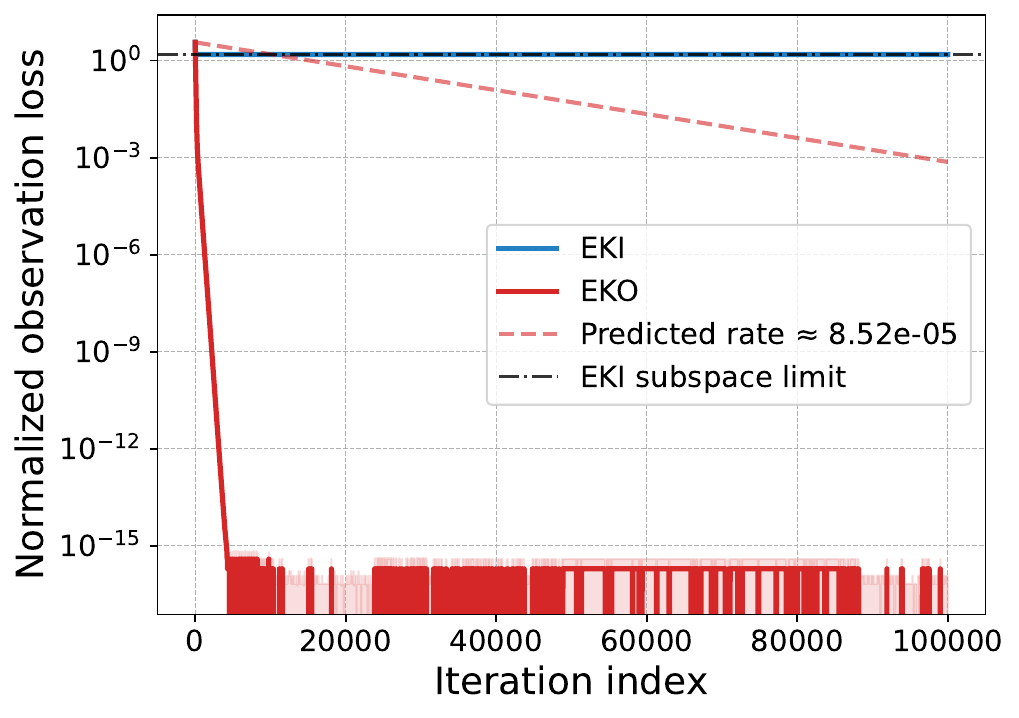}
        \caption{Observation-space error.  }
        \label{fig:EKO_obs_space}
    \end{subfigure}
    \hfill
    \begin{subfigure}[b]{0.49\textwidth}
        \centering
        \includegraphics[width=\textwidth]{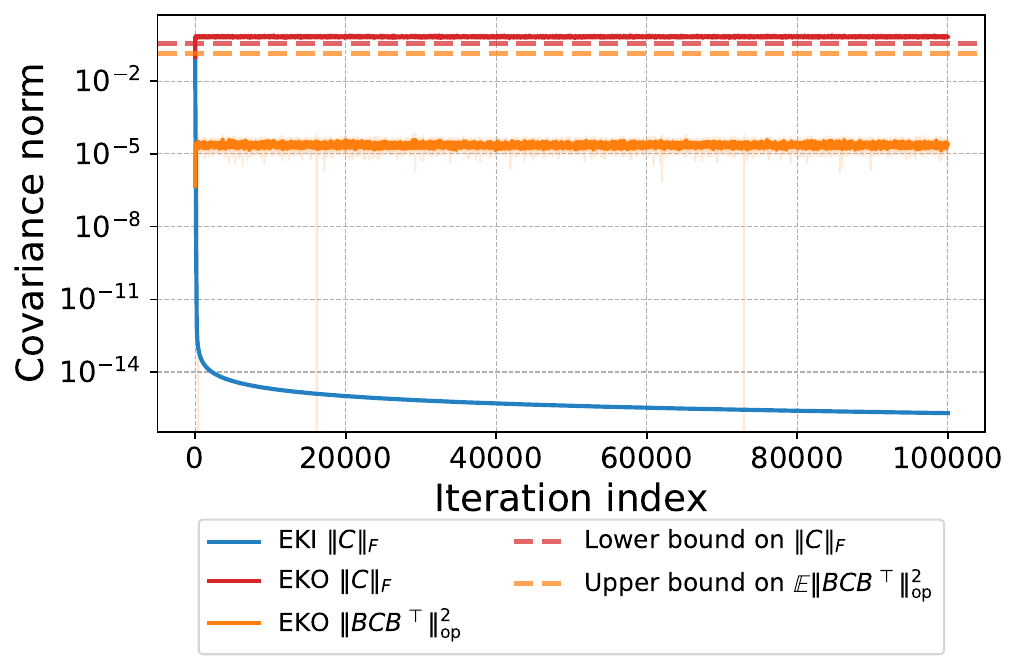}
        \caption{Covariance norms.}
        \label{fig:cov_collapse_EKO}
    \end{subfigure}

    \caption{Comparison between EKO and EKI in the 1D linear transport equation model for $10$ runs
with $m = 8$ observation points, discretised dimension $n = 20$ and $J = 10$ particles. The observational noise covariance is $\Gamma = 50\, I_m$, and the regularisation parameter
$\alpha = 7.2$ with prior mean $0$, leading to a condition number $\kappa \approx 2.32$. Both methods use the stepsize $h = 1/(4 \lbm) \approx 12.9$.}
    \label{fig:EKO_general}
\end{figure}

To validate the theoretical results, we choose a low dimensional setting where $n=20$. In Figure~\ref{fig:EKO_general}, we report the results of EKO on the one-dimensional linear transport equation. For comparison purposes, we fix the stepsize for EKI and EKO to $h=1/(4\lbm)$, and set $\sigma^2=0.09$ and $R=0.0024$, so that $\rho<1$. In Figure~\ref{fig:EKO_obs_space}, we show the relative loss in the observation space for EKO and EKI. While the guaranteed decrease per iteration for EKO is very small for these parameters ($1-\gamma_h\sim 10^{-4}$, already saturated in $h$), EKI convergence stalls once it decreases to best approximation in its initial subspace. In practice EKO converges much faster; its observation loss reaches an error tolerance of $10^{-10}$ in $2629$ iterations at most (over $10$ runs). In Figure~\ref{fig:cov_collapse_EKO}, we plot the covariances' Frobenius norm, alongside the theoretical lower bound given by Lemma~\ref{lem:cov_lower_bound}, and the squared operator norm of the covariance in the observation space, alongside the upper bound on its expectation given by Corollary~\ref{corr:upper_bound_secondorder}. Both theoretical bounds are validated by the experimental results. 

\subsubsection{Rate improves with the product of the stepsize and noise level}
\begin{figure}[h!]
    \centering
    \begin{subfigure}[b]{0.49\textwidth}
        \centering
        \includegraphics[width=\textwidth]{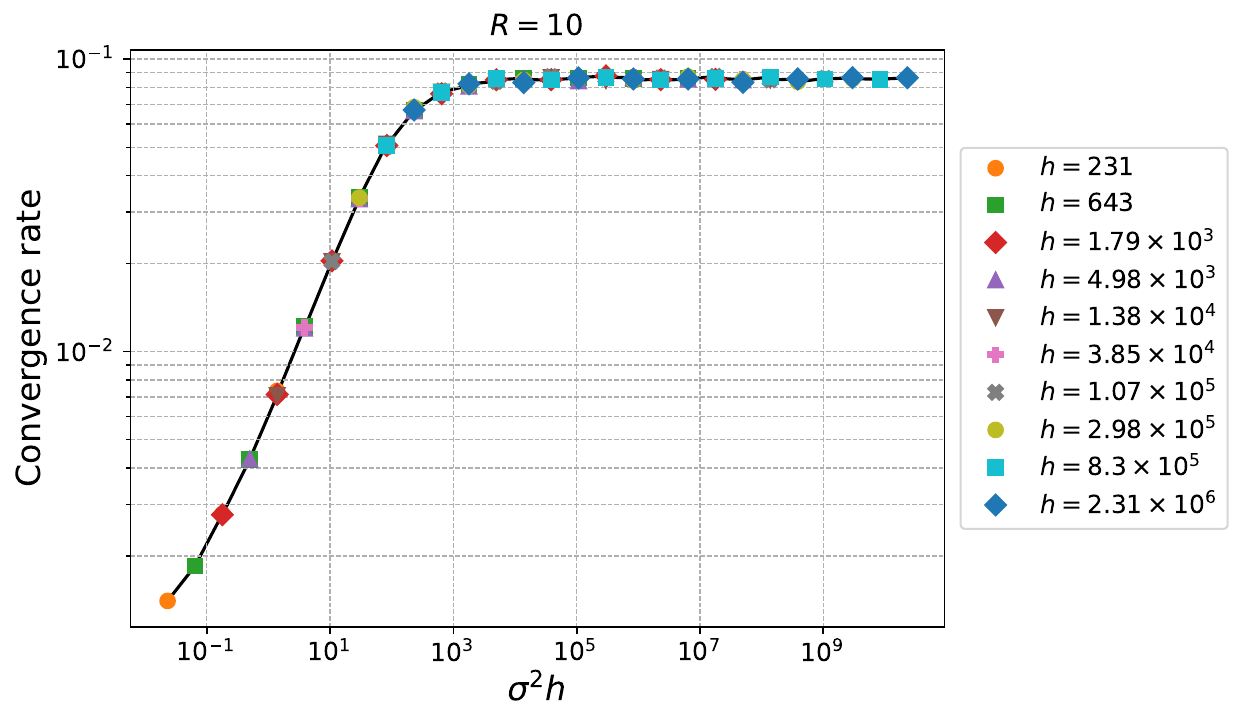}
        \caption{Convergence rate vs $\sigma^2 h$.}
        \label{fig:EKO_rate_vs_sigma}
    \end{subfigure}
    \hfill
    \begin{subfigure}[b]{0.49\textwidth}
        \centering
        \includegraphics[width=\textwidth]{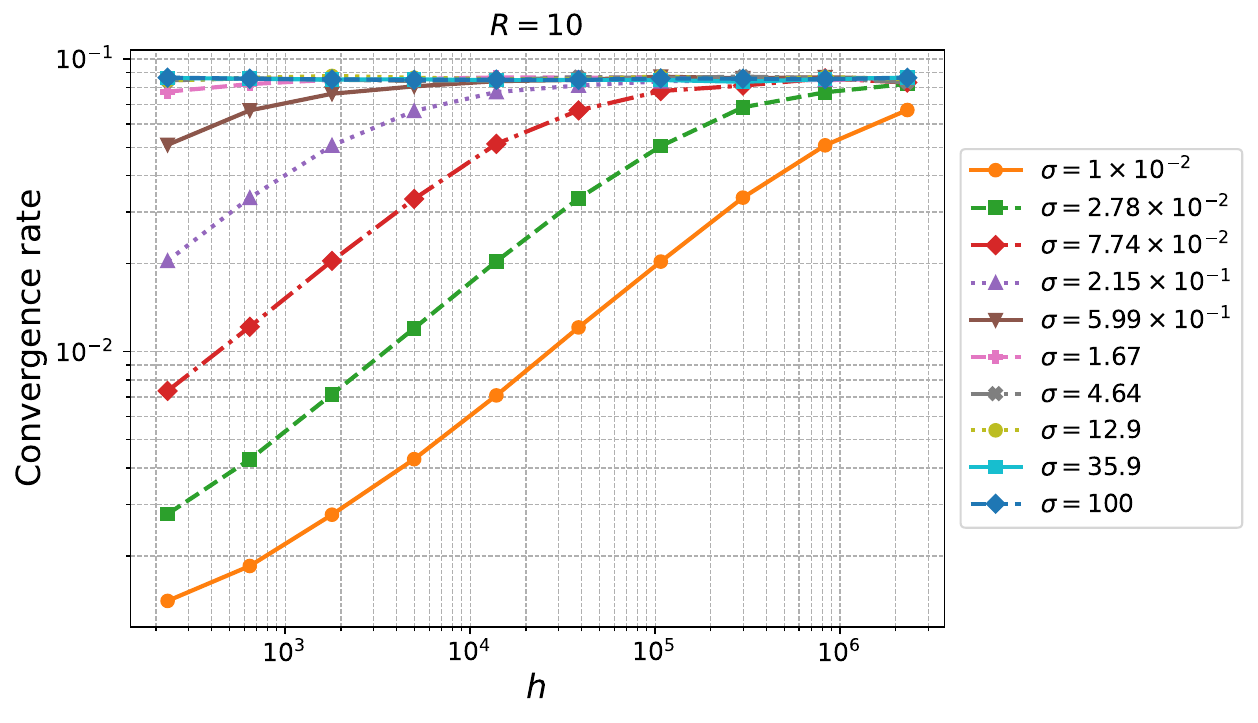}
        \caption{Convergence rate vs the stepsize.}
        \label{fig:EKO_rate_vs_h}
    \end{subfigure}

    \caption{Convergence of EKO for the 1D linear transport equation: $10$ runs of $2000$ iterations,
with $m = 50$ observation points, discretisation dimension $n = 120$ and $J = 20$ particles.
The observational noise covariance is $\Gamma = 100 I_m$ and the prior mean is
$m_{\text{prior}} = 0$, and the condition number is
$\kappa \approx 3.45$. The ensemble is initialised at a perturbation of the MAP estimator,
$x_{\mathrm{MAP}} + 0.5\,\xi$ with $\xi \sim \mathcal N(0, I_n)$. }
    \label{fig:EKO_stepsize_noise}
\end{figure}

The rate \eqref{eq:gamma_xform} is predicted by Theorem~\ref{thm:cvg_it_descent_prop} to improve monotonically with $h\sigma^2$ and then to saturate. Figure~\ref{fig:EKO_rate_vs_sigma} plots this rate against the product of the noise variance and the stepsize, confirming the prediction. Figure~\ref{fig:EKO_rate_vs_h} shows the rate against the stepsize for several noise levels. Both confirm the prediction that the rate increases with $\sigma$ and with $h$, and eventually saturates.

\subsubsection{Rate improves with a larger ratio of radius over noise level}\label{sec:ratio_radius_experiment}
\begin{figure}[h!]
    \centering
    \begin{subfigure}[b]{0.49\textwidth}
        \centering
        \includegraphics[width=\textwidth]{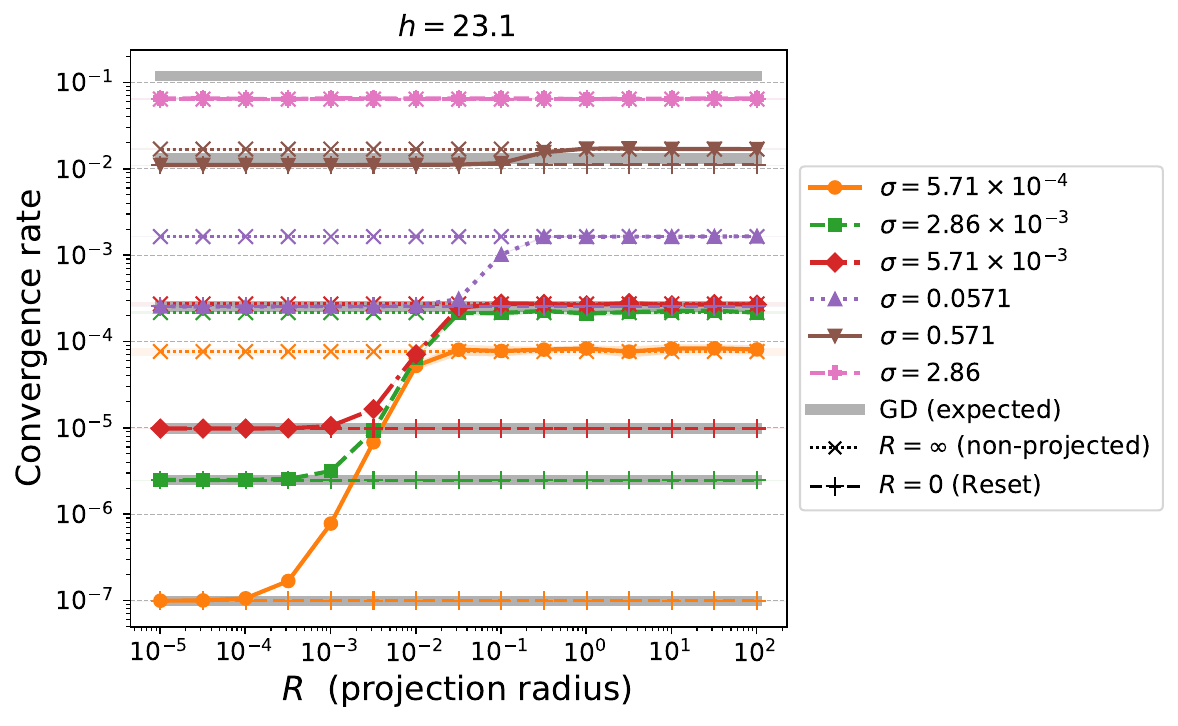}
        \caption{Convergence rate against $R$.}
        \label{fig:rate_vs_ratio}
    \end{subfigure}
        \begin{subfigure}[b]{.49\textwidth}
        \centering
        \includegraphics[width=\textwidth]{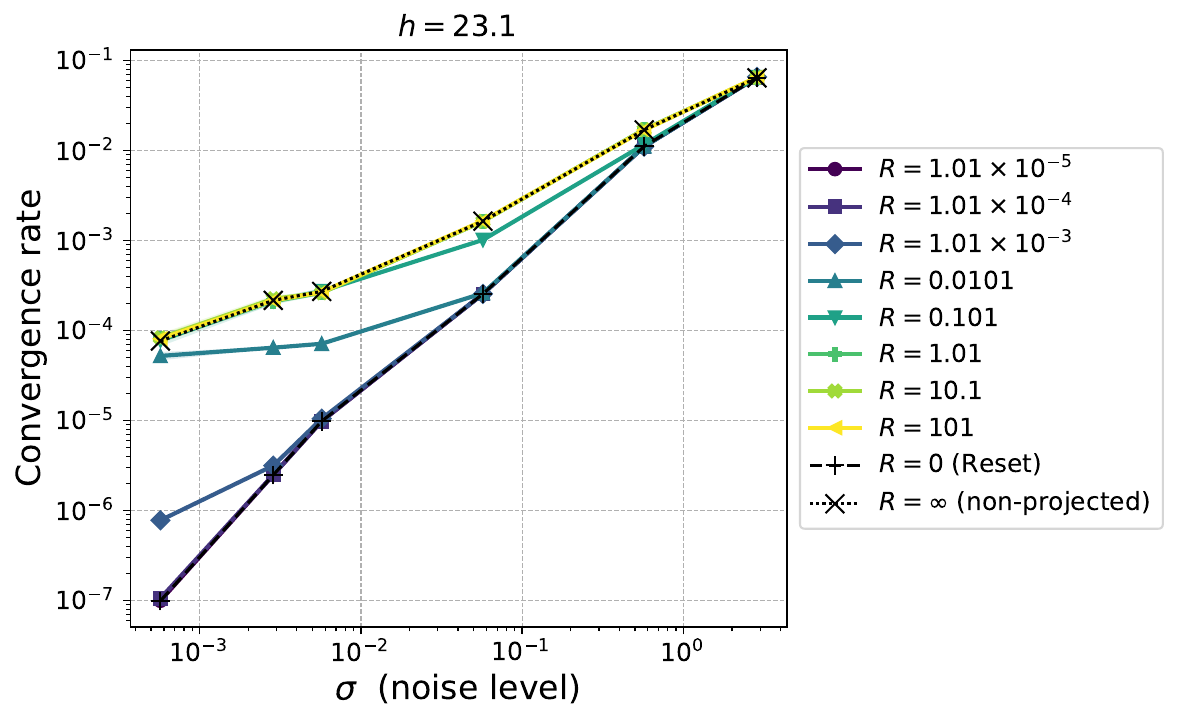}
        \caption{Convergence rate against $\sigma$.
}
        \label{fig:rate_vs_noise}
    \end{subfigure}

    \caption{Convergence rate of EKO for the 1D LTE with the same set-up as in Figure~\ref{fig:EKO_stepsize_noise}, with $10$ runs of $10^4$ iterations and stepsize $h=23.1$. }
    \label{fig:EKO_rate_ratio}

\end{figure}

We now investigate how the empirical rate depends on the ratio between the projection radius and the noise level, and show that the theoretical preference for small $\rho$ is not a good guideline in practice.  Figure~\ref{fig:rate_vs_ratio} shows the empirical rate as a function of $R$ for several noise levels and a fixed stepsize $h$. For comparison, we also report the rates of the two limiting variants discussed in Section~\ref{sec:discussions_theorem}, the Reset EKO scheme ($R \to 0$)
and the unprojected scheme ($R \to \infty$).

For each noise level, the rate has a lower plateau for small $R$ and an upper plateau for large $R$, with a transition between $R\approx10^{-4}$ and $R\approx10^{-1}$ that moves to larger $R$ as $\sigma$ grows. The lower plateau rate matches the Reset EKO rate, and the upper plateau matches the unprojected scheme one. This confirms the understanding that setting $R$ very small results in the projection being always active, while setting $R$ sufficiently large leads to the opposite effect. For small $R$, the ensemble is reset around the anchor, and its covariance reduces to that of the noise. Interestingly, the rate of the Reset EKO method matches the rate $-\log q_{\mathrm{GD}}(h_{\mathrm{eff}})$ of gradient descent (GD), where $q_{\mathrm{GD}}(h_{\mathrm{eff}}) = \max_i \big|1 - h_{\mathrm{eff}}\lambda_i\big|$ is its contraction factor with an effective stepsize $h_{\mathrm{eff}} = c_0\sigma^2 h$. Heuristically, the Reset EKO behaves, in expectation, like a GD step with effective stepsize $h_{\mathrm{eff}}$. The effective stepsize can be obtained with a first order approximation in expectation of the Kalman gain. For large $R$, the projection is never active, as shown by the fact that the rate of the upper plateau matches the rate of the unprojected variant. In contrast to the theoretical derivation in Section~\ref{sec:discussions_theorem}, the regime favoured by the rate~\eqref{eq:rate_saturation}, $\rho \ll 1$, yields the slowest empirical convergence. 

Figure~\ref{fig:rate_vs_noise} shows the rate against $\sigma$ for several radii. Here theory and experiment agree: as $\sigma$ grows at fixed $R$, $\rho\to0$ and the guaranteed rate becomes independent of $R$, and empirically the curves for different $R$ nearly coincide for large $\sigma$. In practice, the choice of $R$ therefore matters little once $h\sigma^2$ is large.

The recommended set-up is to set an inactive projection, with a large enough $R$, and an arbitrarily large stepsize--noise product $h \sigma^2$. Note that any finite $R$, however large, is still covered by Theorem~\ref{thm:cvg_it_descent_prop}; only the guaranteed rate weakens. The variant without projection is treated in \cite[Chapter~4]{Leroy2026thesis}. 

\subsubsection{Rate scales linearly with ensemble size} 
\begin{figure}[h!]
    \centering
    \begin{subfigure}[b]{0.48\textwidth}
        \centering
        \includegraphics[width=\linewidth]{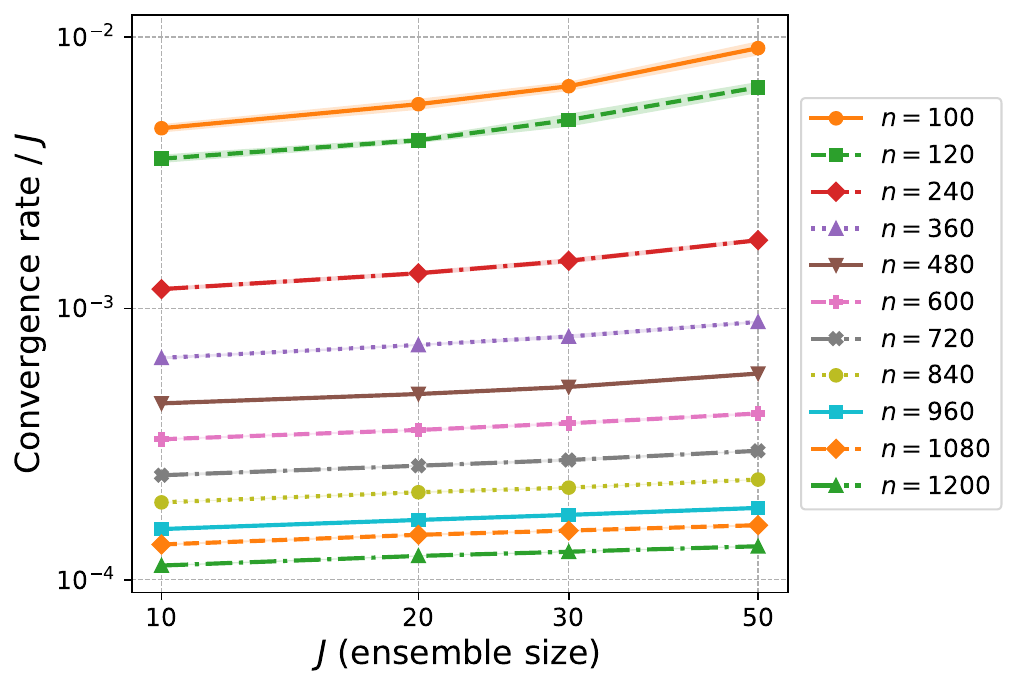}
        \caption{Convergence rate per ensemble member against ensemble size. }
        \label{fig:EKOS_J_vs_rate}
    \end{subfigure}
    \hfill
    \begin{subfigure}[b]{0.48\textwidth}
        \centering
        \includegraphics[width=\linewidth]{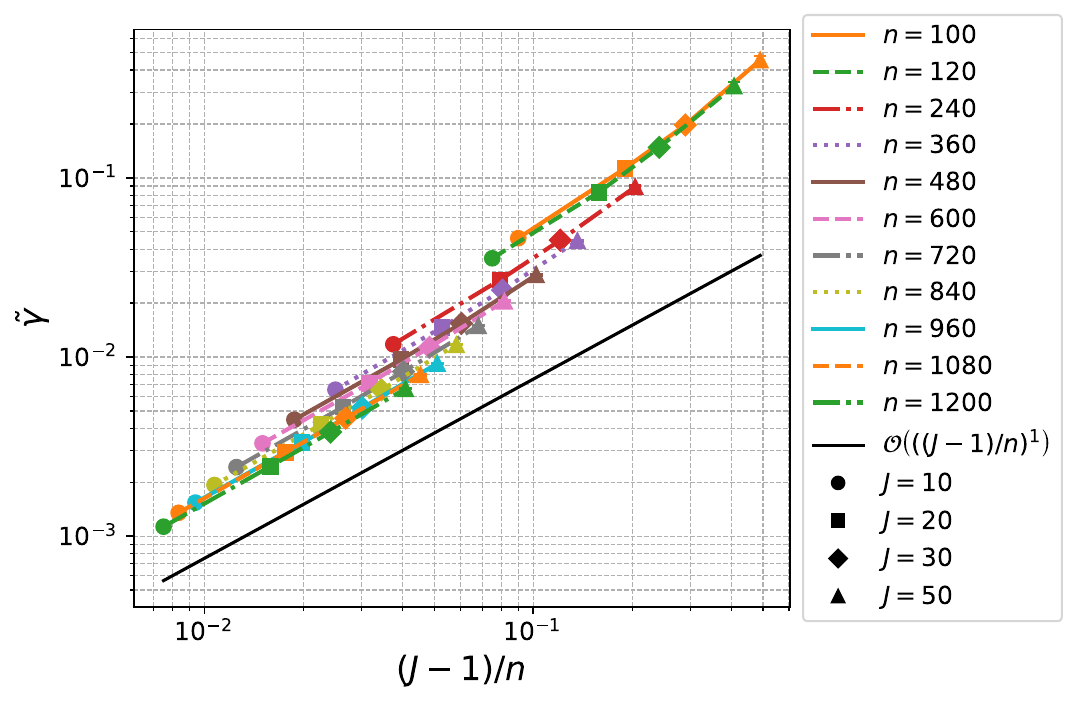}
        \caption{Convergence rate against $(J-1)/n$.}
        \label{fig:EKOS_J_vs_rate_comp2}
    \end{subfigure}
    \caption{Results for the 1D linear transport equation with discretisation dimension $n \in \{100, \dots, 1200\}$ and ensemble size $J \in \{10,20,30,50\}$. Each problem has $m \approx 5n/12$ observation points, observation noise variance $100$, regularisation $\alpha \in [10.2, 18.6]$ chosen by the discrepancy principle (condition numbers $\kappa(B^\top B) \in [11, 25]$) and stepsize $h = 0.25/\lbm $. For every $(n,J)$, $\sigma$ and $R$ are set in the saturation regime. Mean $\pm$ one standard deviation of the fitted rate over $10$ runs.}
    \label{fig:EKO_sizeJ_sizen}
\end{figure}

In this section, we investigate empirically how to choose the ensemble size and how the convergence rate scales with the parameter dimension $n$. The parameters $h$, $\sigma$ and radius $R$ are large enough that increasing them further no longer changes the rate, consistent with the conclusion in Section~\ref{sec:ratio_radius_experiment}. Since each iteration costs $J$ forward evaluations, we report both the estimated log-error reduction per iteration, $\tilde\gamma$, and the reduction per forward evaluation, $\tilde\gamma/J$. The rate~\eqref{eq:def_gamma_rate_short} depends on $J$ only through $c_0=(J-1)/J\in[1/2,1)$ and therefore varies little with the ensemble size. In effect, the upper bound on the conditional covariance depends on the noise and number of ensemble members, but it is not reflected in the theoretical rate as we use the anchor-centred projection radius $R$ to yield that upper bound. Figure~\ref{fig:EKOS_J_vs_rate} shows the rate per forward evaluation, $\tilde\gamma/J$, against $J$. Since the cost of reducing the error by a factor $\varepsilon$ is proportional to $J/\tilde\gamma$, 
a horizontal line means that this cost does not depend on $J$. If $\tilde\gamma$ were independent 
of $J$, as the theory suggests, $\tilde\gamma/J$ would decay like $1/J$ (slope $-1$ in log--log scale) and the smallest ensemble would be the cheapest. Instead, the curves are approximately flat: $\tilde\gamma$ grows at least linearly with $J$, so a larger ensemble does not increase the cost of reaching a given accuracy. For small $n$ the curves even increase slightly, i.e.\ larger ensembles become more efficient; this effect dissapears as $n$ grows. Regarding the parameter dimension, the theoretical rate decays like $n^{-2}$ for large $n$. Figure~\ref{fig:EKOS_J_vs_rate_comp2} shows $\tilde \gamma$ against $(J-1)/n$. This ratio is the share of parameter directions explored per iteration by the $J-1$ perturbed particles. When the parameter dimension is large enough compared to the ensemble size $J$, the data follow the slope-one line, that is, $\tilde \gamma\propto(J-1)/n$, which is better than what the theory suggests. Since the empirical rates for different choices of $n$ fall on the same order-one slope, the forward evaluations required to reach a given log-error reduction grow linearly with $n$. The regime where $J$ is comparable to $n$, where the rate grows faster than linearly and larger ensembles become more efficient, is of limited practical interest.

\subsubsection{Comparison with DEKI}
\label{sec:DEKI}

\begin{figure}[h!]
    \centering
    \includegraphics[width=\linewidth]{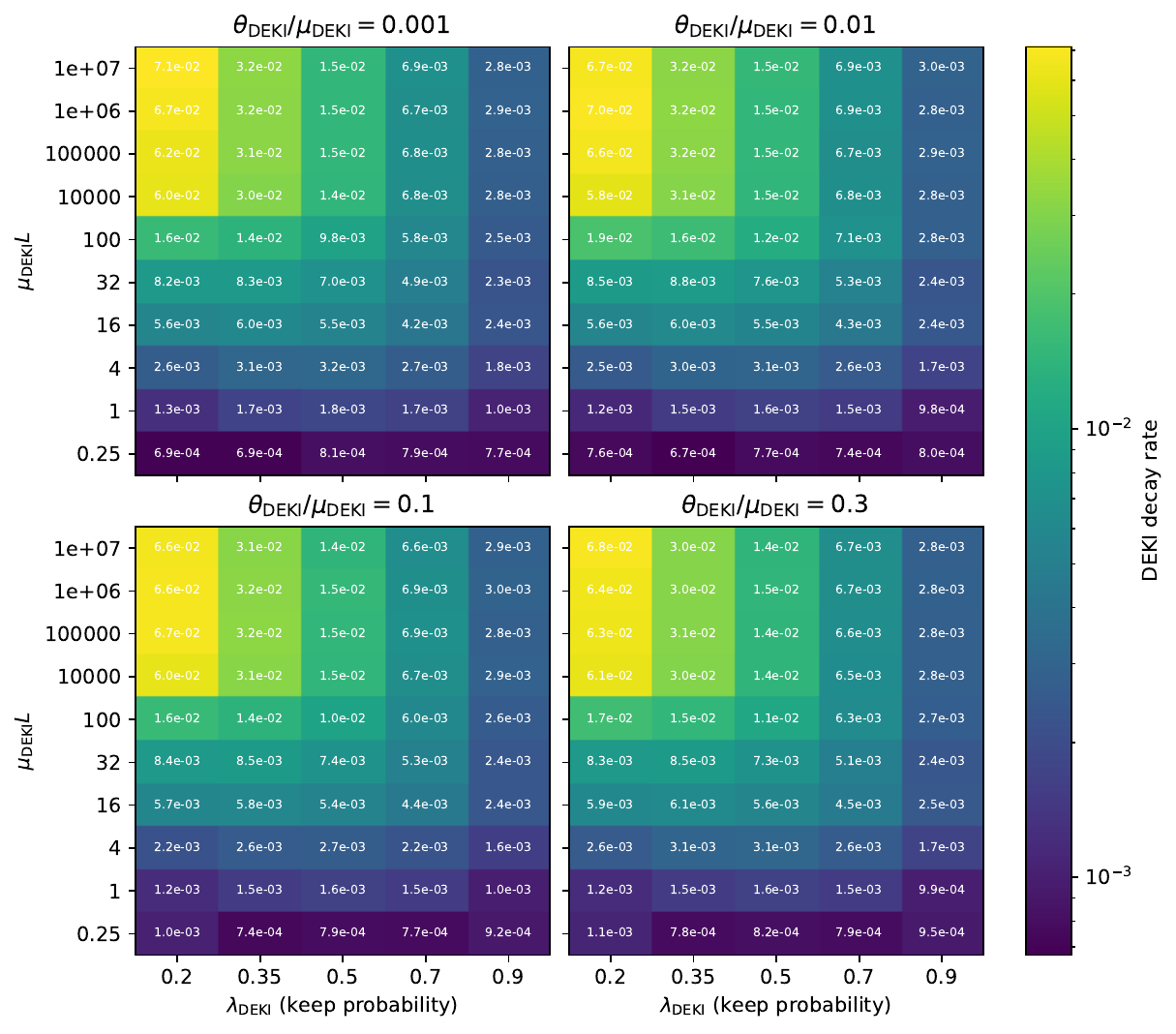}
    \caption{Estimated DEKI convergence rates for the 1D linear transport equation with dimension $ n=120 $ and ensemble size $ J=20 $. All experiments use $ \alpha = 31.3 $ (condition numbers $ \kappa $ in the range $ 39 $), $ m = 50 $ observation points, and observation noise variance $10$. We maximise the value on a grid of
values of the product of the mean stepsize and the Lipschitz constant,
$\mu_{\mathrm{DEKI}} L \in \{0.25, 1, 4, 16, 32, 10^{2}, 10^{4}, 10^{5}, 10^{6}, 10^{7}\}$,
of the ratio $\frac{\theta_{\mathrm{DEKI}}}{\mu_{\mathrm{DEKI}}} \in \{0.001, 0.01, 0.1, 0.3\}$,
where $\theta_{\mathrm{DEKI}}$ is the deviations stepsize, and of the dropout keep probability
$\lambda_{\mathrm{DEKI}} \in \{0.2, 0.35, 0.5, 0.7, 0.9\}$.
The best rate, $\approx 7.1 \times 10^{-2}$, is attained at $\mu_{\mathrm{DEKI}} L = 10^{7}$,
$\frac{\theta_{\mathrm{DEKI}}}{\mu_{\mathrm{DEKI}}} = 10^{-3}$ and $\lambda_{\mathrm{DEKI}} = 0.2$. 
    \label{fig:DEKI_sweep}}
\end{figure}

In the literature, we found that the closest comparison for EKO is DEKI. Instead of adding noise, it exploits a dropout mask vector, $\chi_{\mathrm{DEKI}}\sim \mathrm{Bernoulli} (\lambda_{\mathrm{DEKI}})$, applied to all ensemble members. The resulting dynamics are driven by their mean update and deviation update, given in \cite{DEKI} as equations (2.8) and (2.9), respectively, and an adaptive stepsize. For a fair comparison, we compute its updates through the same $J\times J$ linear system as for EKO, normalise the deviations instead of the stepsize, and tune the three DEKI parameters by a sweep (Figure~\ref{fig:DEKI_sweep}), allowing the mean stepsize $\mu_{\mathrm{DEKI}}$ to exceed its theoretical bound $1/L$. EKO is run in its saturated regime. 

\begin{figure}[h!]
    \centering

    \begin{subfigure}[b]{0.48\textwidth}
        \centering
        \includegraphics[width=\linewidth]{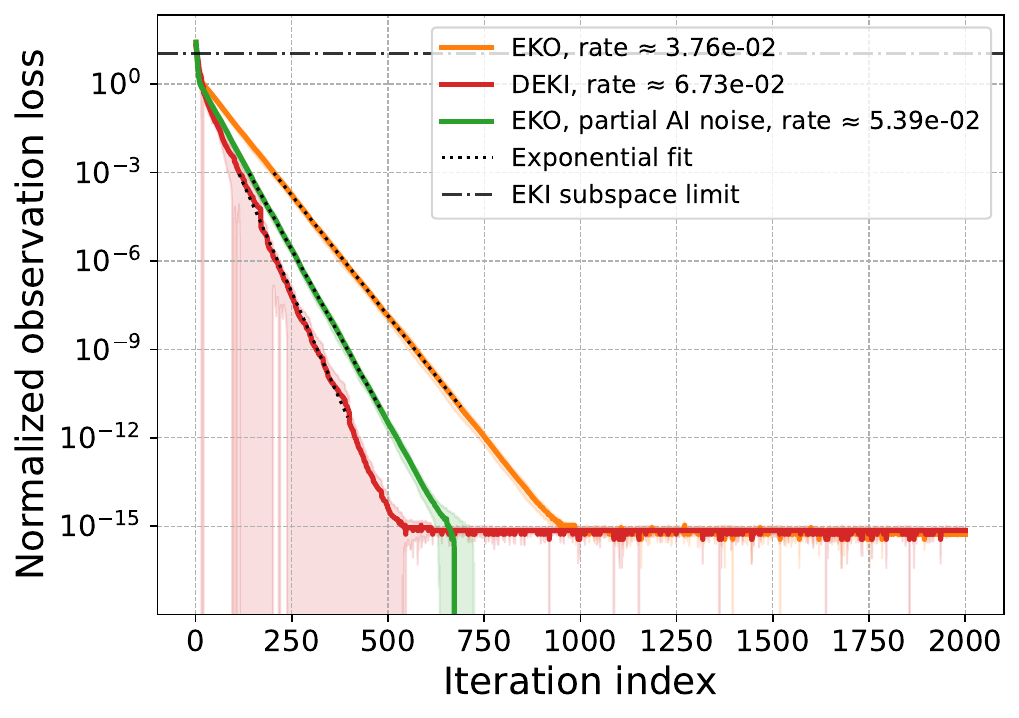}
        \caption{Observation loss.}
        \label{fig:EKO_DEKI_error}
    \end{subfigure}
    \hfill
    \begin{subfigure}[b]{0.48\textwidth}
        \centering
        \includegraphics[width=\linewidth]{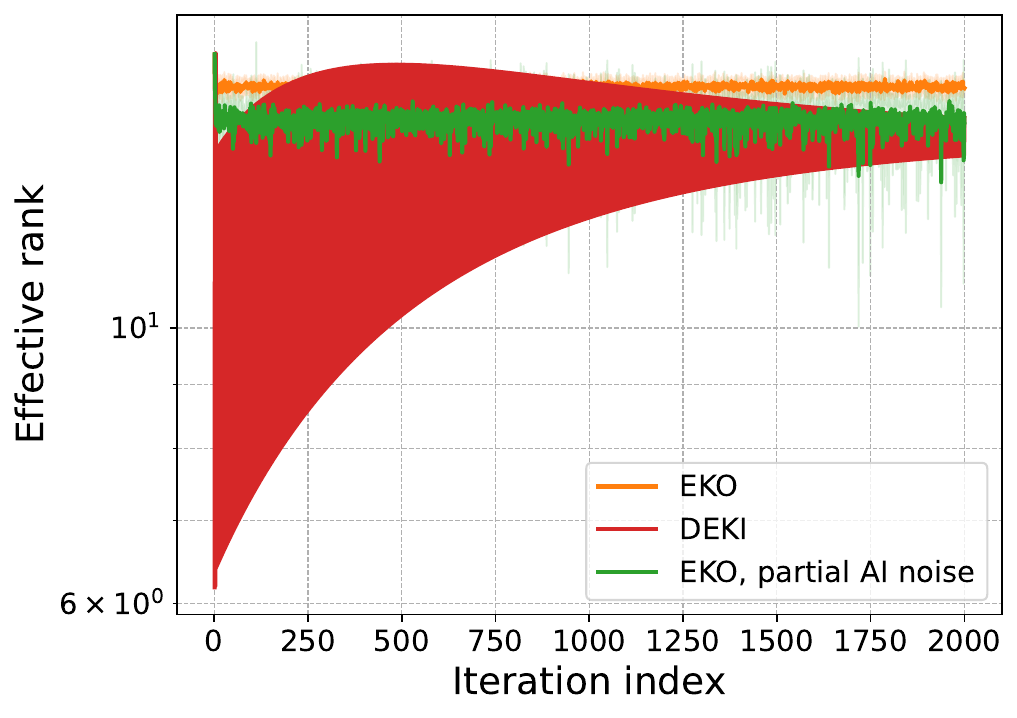}
        \caption{Effective rank of the related covariances.}
        \label{fig:EKO_DEKI_trace}
    \end{subfigure}
    \caption{Comparison of EKO and DEKI for the 1D linear transport equation with dimension $n = 120$ and ensemble size $J = 20$. The problem has $m = 50$ observation points, observation noise variance $10$, and regularisation $\alpha \approx 31.3$, with condition number $\kappa(B^\top B) \approx 39$. EKO variants use $h = 0.25/\|B\|_2^2$ with $\sigma = 743$ and $R = 2300$ (saturated regime). DEKI uses the tuned mean step $\mu = 10^7/\|B\|_2^2$, deviation step $\theta = 10^{-3}\mu$ and keep probability $0.2$. Mean $\pm$ one standard deviation over 10 runs. ``Partial AI noise'' denotes the partially affine invariant noise of Section~\ref{sec:affine_invariance}. The rate differs slightly from Fig~\ref{fig:DEKI_sweep} because it averages over a different set of 10 runs.}
    \label{fig:EKO_vs_DEKI}
\end{figure}

Figure~\ref{fig:EKO_vs_DEKI} shows that both methods yield rates of comparable order, with DEKI presenting a rate about 1.8 times that of EKO ($6.7\cdot10^{-2}$ against $3.8\cdot10^{-2}$). In terms of forward evaluations, the per-iteration cost of the methods is equivalent. In effect, the dropout mask of DEKI hides random coordinates in the mean update so that the ensemble moves beyond its initial span. In expectation over the mask, the preconditioner term is $\lambda_{\mathrm{DEKI}}^2 C + \lambda_{\mathrm{DEKI}} (1-\lambda_{\mathrm{DEKI}}) \mathrm{diag}(C)$ \cite[Section~2.2]{DEKI}.  The first term is the standard EKI preconditioner, which aligns asymptotically with a Newton step $(B^\top B )^{-1}$, while the second term is full rank. In EKO, at saturation, the covariance is dominated by the isotropic noise contribution $\tau$ of Lemma~\ref{lem:cov_lower_bound}, so that the effective preconditioner is closer to $\tau I$ than to $(B^\top B )^{-1}$. To validate our interpretation, we implement a version of EKO that retains partially the natural affine structure of EKI, by implementing the partially affine invariant variant presented in Section~\ref{sec:affine_invariance}, i.e.\ with the direction-based noise for the particles $i=2,3$ instead of the full noise \eqref{eq:noise_partial_ai}. The gap between the rate of the partial affine invariant variant and DEKI decreases, confirming our understanding. Finally, Figure~\ref{fig:EKO_DEKI_trace} shows the effective rank of the covariance, a proxy for the dimension of the explored subspace. The methods closer to affine invariance explore a smaller subspace but converge faster, which suggests a trade-off between exploration and affine invariance. In practice, EKO remains a competitive approach due to its ease of implementation; tuning it requires only selecting arbitrarily large stepsize $h$, noise level $\sigma$, and projection radius $R$, without the need for a parameter sweep. 

\subsection{Darcy flow}
We aim to recover the log-permeability $a$ in a 2D elliptic equation on $\Omega = [0,1]^2$, given by
\begin{align}
    - \nabla \cdot (\exp(a(x)) \nabla v(x)) = f(x), \qquad v|_{\partial \Omega} = 0,
\end{align}
with $f(x)=13\pi^2\sin(2\pi x_1)\sin(3\pi x_2)$, from noisy point observations of $v$. We solve the PDE with piecewise-linear finite elements on a uniform triangulation of an $N\times N$ grid ($N=32$).

We use a truncated Karhunen--Lo\`eve expansion of the log-permeability $a = \sum_{i=1}^{n} u_i\,\phi_i$, where the modes $\phi_i=\sigma_{\mathrm{init}} N\sqrt{\mu_i}\,e_i$ come from the eigenpairs $(\mu_i,e_i)$, in decreasing order of $\mu_i$, of the covariance kernel
\[
c(x,x') = \exp\!\left(-\frac{(x_1-x_1')^2}{2\ell_x^2}\right)\exp\!\left(-\frac{(x_2-x_2')^2}{2\ell_y^2}\right)
\]
on the grid, with correlation lengths $(\ell_x,\ell_y)=(0.1,0.05)$. We keep the smallest number of modes, at least $10$, that captures a fraction $1-10^{-3}$ of the total variance, which gives $n=254$. The Gaussian distribution \(\mathcal N(0,\sigma_{\mathrm{init}}^2 I_n)\), with \(\sigma_{\mathrm{init}}=0.1\), is used to generate both the initial ensemble and the true parameter \(u^\dagger\). Since $\sigma_{\mathrm{init}}$ enters both the modes and the distribution of $u$, the resulting field $a$ has pointwise standard deviation of order $\sigma_{\mathrm{init}}^2 N \approx 0.3$; for the true parameter, $\exp(a^\dagger)$ ranges over $[0.35,\,2.2]$. 
Let $\mathcal G:\mathbb R^n\to\mathbb R^m$ denote the parameter-to-observation map, defined by $\mathcal G(u)=(v(x_j;u))_{j=1}^m$, where $v(\cdot;u)$ is the solution of the elliptic PDE associated with the log-permeability field $a(\cdot;u)$ and $(x_j)_{j=1}^m$ are $m=64$ equispaced interior observation nodes. The noisy observations are generated as $y=\mathcal G(u^\dagger)+\eta$, where $\eta\sim\mathcal N(0,\varepsilon^2 I_m)$ with $\varepsilon=10^{-3}$.
As in the linear case, we focus on the Tikhonov functional $\Phi(u)=\tfrac12\|G(u)-\hat z\|^2$ with $G(u)=\bigl(\varepsilon^{-1}\mathcal G(u),\,\sqrt{\alpha}\,\sigma_{\mathrm{init}}^{-1}u\bigr)$ and $\hat z=(\varepsilon^{-1}y,0)$, where $\alpha$ is $10$ times the value given by the discrepancy principle, to keep the run time manageable. The reference minimiser $u_{\mathrm{MAP}}$ is computed with the Levenberg--Marquardt method (\texttt{scipy.optimize.least\_squares}), with a tolerance of $10^{-15}$ in the observation space. Since \(\Phi\) is nonconvex, global optimality of \(u_{\mathrm{MAP}}\) is not guaranteed, and errors are reported relative to this reference minimiser. EKI is run with $h=10^{-5}$, as it becomes unstable for larger stepsizes, whereas EKO uses $h=1$.

\begin{figure}[h!]
    \centering

    \begin{subfigure}[b]{0.48\textwidth}
        \centering
        \includegraphics[width=\linewidth]{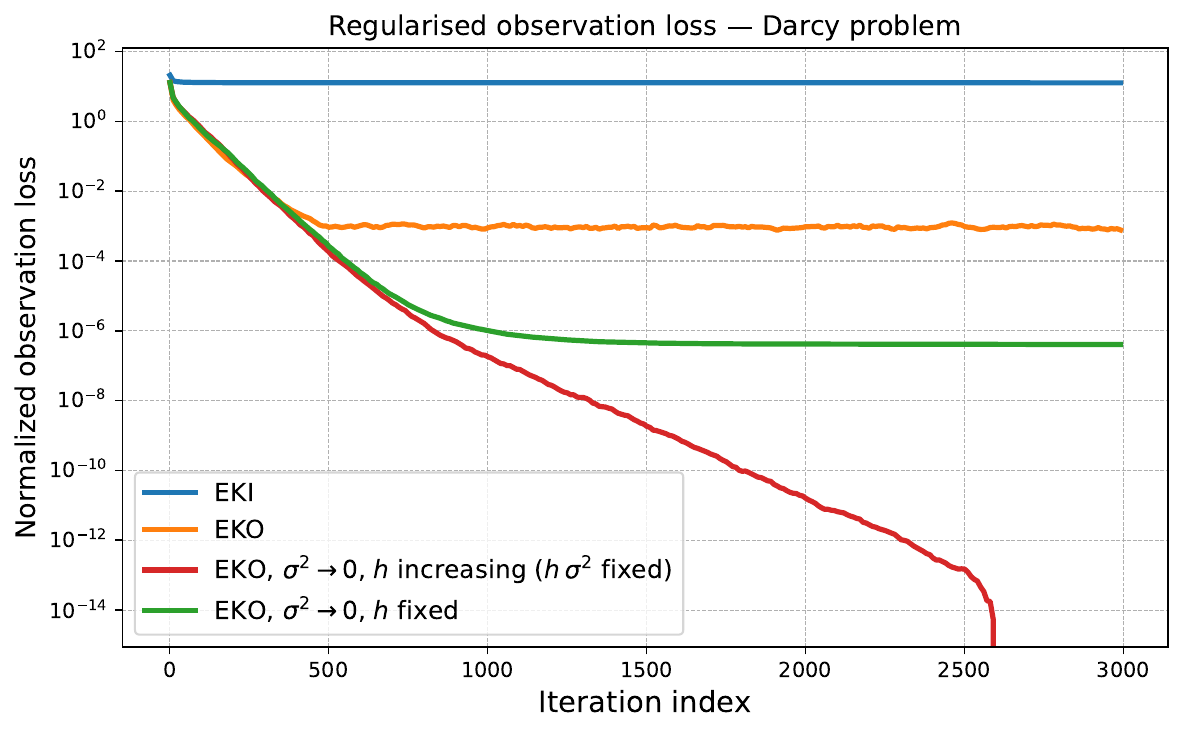}
        \caption{Normalised observation loss}
        \label{fig:EKO_nl_1}
    \end{subfigure}
    \hfill
    \begin{subfigure}[b]{0.48\textwidth}
        \centering
        \includegraphics[width=\linewidth]{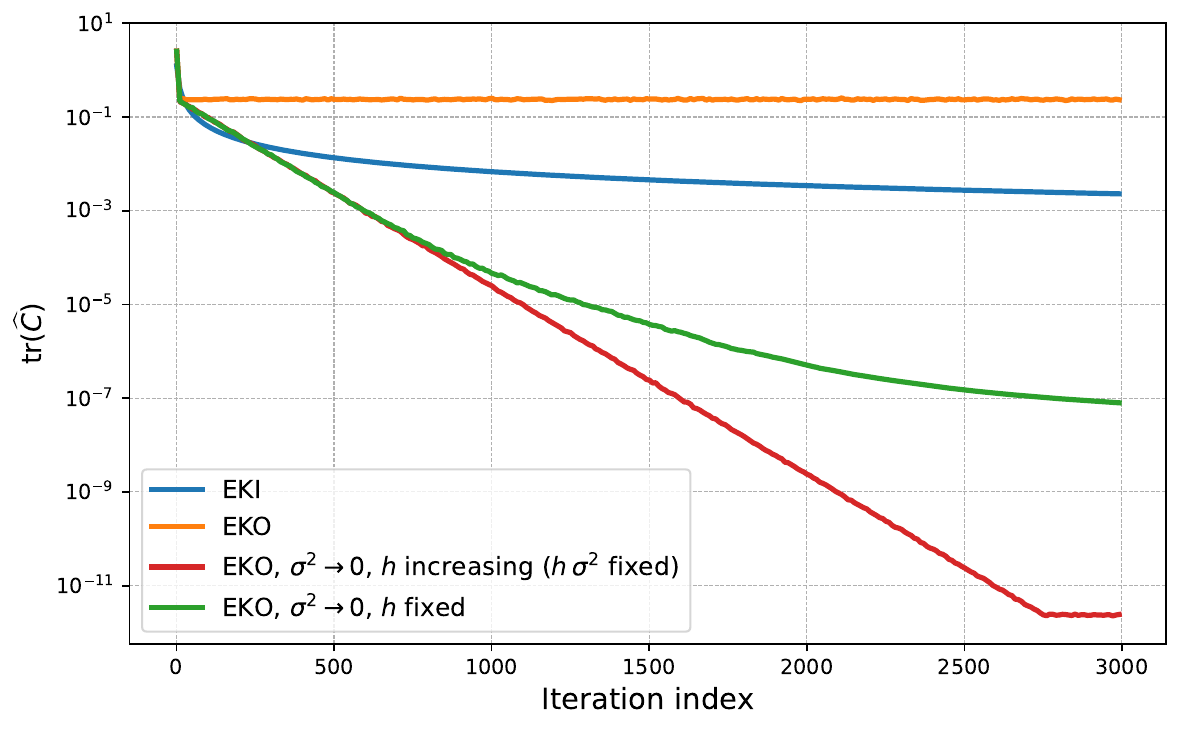}
        \caption{Covariance trace.}
        \label{fig:EKO_nl_2}
    \end{subfigure}
\caption{Results for the Darcy problem with $3000$ iterations, and $J=15$ and one run. EKI: $h=10^{-5}$, ensemble mean. EKO: anchor particle,
$h=1$, $R=100$, and either constant noise $\sigma^2=10^{-3}$, or decaying noise
$\sigma_k^2=\max(10^{-3}\cdot10^{-4k/1000},\,10^{-14})$ with either fixed $h$ or $h_k=h\,\sigma_0^2/\sigma_k^2$
($h_k\sigma_k^2$ constant).}

    \label{fig:darcy}
\end{figure}

In Figure~\ref{fig:darcy}, EKO with constant noise (orange curve) stalls at a level set by $\sigma^2=10^{-3}$. For nonlinear forward maps, the ensemble cross-covariance only approximates the preconditioned gradient up to an error that grows with the noise level, since the gradient is a local quantity. The noise therefore has to be decreased over the iterations.

\begin{figure}[h!]
    \centering
     
        \centering
        \includegraphics[width=\linewidth]{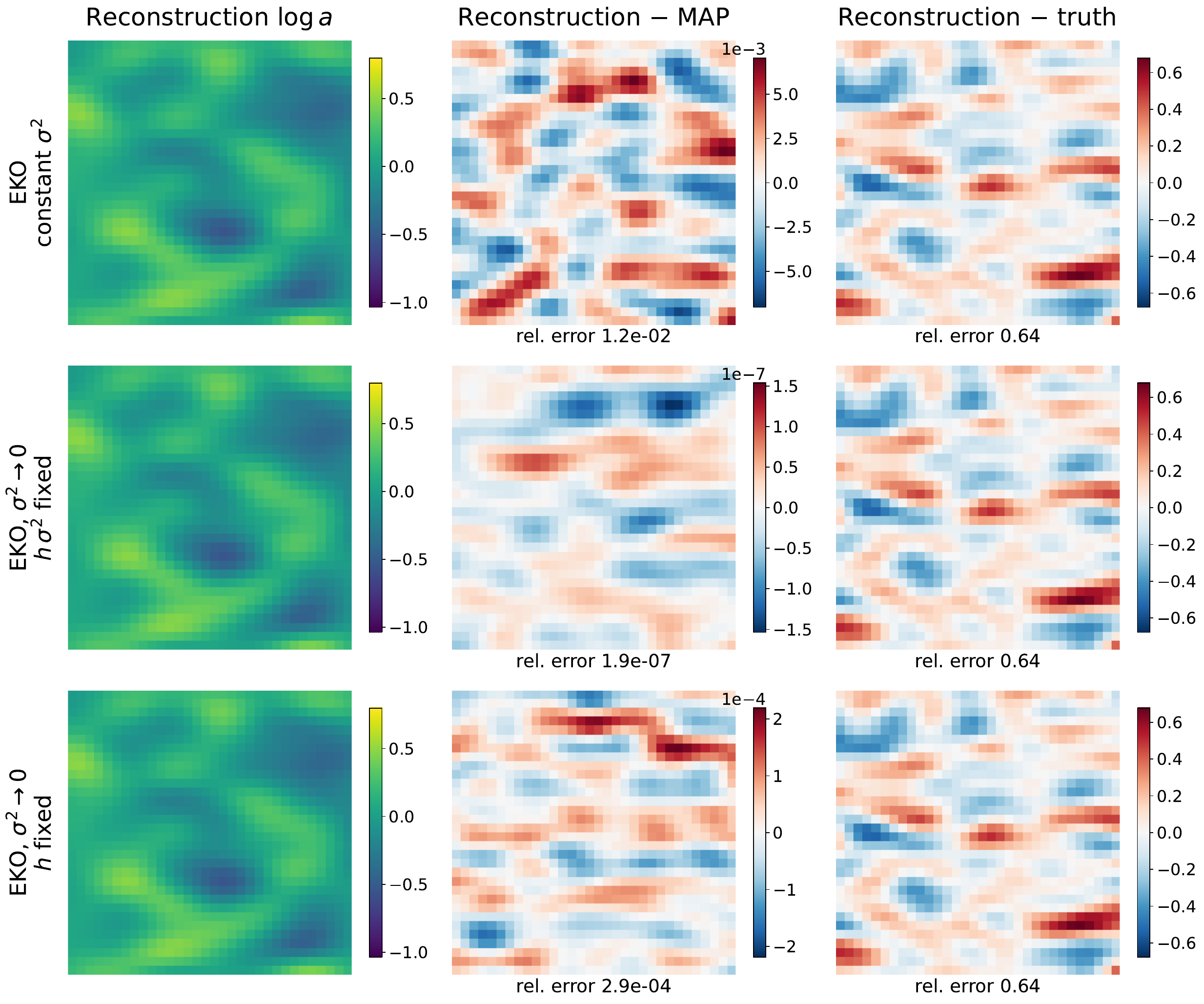}
\caption{The columns show respectively the heatmap of the reconstruction of the log-permeability, its error w.r.t. $u_{\mathrm{MAP}}$ and w.r.t. $u^\dagger$ after $3000$ iterations with $J=15$. First row uses EKO ($h=1$, $R=100$) with constant noise $\sigma^2=10^{-3}$, second with
the decaying noise $\sigma_k^2=\max(10^{-3}\cdot10^{-4k/1000},\,10^{-14})$ of Figure~\ref{fig:darcy} and $h_k\sigma_k^2$ fixed, and third row with the same schedule and $h$ fixed.}
\label{fig:darcy_pics}
\end{figure}

We decrease the noise geometrically (see the caption of Figure~\ref{fig:darcy}). Decreasing $\sigma_k$ alone (green curve) slows convergence down, because the effective stepsize $h\sigma_k^2$ shrinks. Keeping $h_k\sigma_k^2$ constant instead (red curve), the quantity that drives the rate in \eqref{eq:gamma_xform}, restores convergence. The schedule was chosen by trial and error; designing it systematically is left for future work. Figure~\ref{fig:darcy_pics} shows the resulting reconstruction errors. Figure~\ref{fig:EKO_nl_2} shows the covariance trace: despite the collapse of the covariance, the adaptive stepsize maintains convergence.

\section{Discussion and Conclusions}
\label{sec:discussions_conclusions_EKO}
We have introduced and analysed a variant of ensemble Kalman inversion in which Gaussian perturbations are added to all but one ensemble member, which serves as the anchor around which particles live. Our main theoretical result (Theorem~\ref{thm:cvg_it_descent_prop}) shows that, for every stepsize $h>0$ and noise level $\sigma>0$, the expected residual of the anchor particle converges linearly in the linear setting. This is underpinned by lower and upper bounds on the expected empirical covariance (Lemma~\ref{lem:cov_lower_bound} and Corollary~\ref{corr:upper_bound_secondorder}), which prevent both ensemble collapse and blow-up. Importantly, it is a derivative-free particle method with a simple practical implementation, similar to EKI, that is computationally cheap. 

We validated the analytical results by applying EKO to a one‑dimensional linear transport equation. The numerical experiments confirm that the residual decrease is linear. The guaranteed rate improves with the product $h\sigma^2$ and saturates, which is also what we observe numerically. The bound is conservative, as it decays like $\kappa^{-2}n^{-2}$, whereas the observed rate scales like $(J-1)/n$, so the cost per forward evaluation hardly depends on the ensemble size. The theoretical rate favours small projection radii, whereas larger radii perform better in practice. This suggests that the Kalman contraction alone may well be sufficient to prevent blow-up. Establishing this rigorously is left for future work. We compare EKO to DEKI and find that both algorithms have a similar order of convergence, confirming that they rely on similar mechanisms. DEKI nevertheless outperforms EKO by a factor of $1.8$, which we postulate is due to DEKI's covariance retaining naturally more the affine invariance structure of EKI. Modifying EKO to retain more of the affine invariance structure closes part of the gap with DEKI. Nonetheless, EKO has two main advantages over DEKI; it is easy to tune as it suffices to set arbitrarily large noise, stepsize and radius, rather than fine-tuning it like in DEKI, and its best rate is obtained in a regime covered by Theorem~\ref{thm:cvg_it_descent_prop}, whereas the best DEKI rate requires $\mu_{\mathrm{DEKI}} L = 10^7$, well outside the range $\mu_{\mathrm{DEKI}} < 1/L$ where DEKI is analysed. The method is also tested numerically on a nonlinear model, where we show experimentally that linear convergence can be obtained under a schedule driving the noise to zero combined with an adaptive stepsize. This suggests that it would be very rewarding to extend our results to the nonlinear setting, ideally proving that the algorithm converges linearly under a decreasing noise schedule combined with an adaptive stepsize. Characterising a good noise schedule is an important direction for future research.

\section*{Acknowledgments}
The authors thank Xin T. Tong for kindly providing a working implementation of Dropout EKI. 
The authors used Claude (Anthropic) and ChatGPT (OpenAI) to identify missing references for the related-work section and draft their BibTeX entries; to check the proofs in Section~\ref{sec:analysis}; to create the Python scripts that run the parameter sweeps and plot Figures~\ref{fig:EKO_stepsize_noise} and~\ref{fig:EKO_rate_ratio}; and to review the editing of the draft. The authors checked every cited work against the original publication, verified all mathematical content, and ran and tested all code. All figures produced by this code are publicly available~\cite{LatzLeroySchillingsWeissmann2026code}. The authors assume responsibility for all content.
\bibliographystyle{siamplain}
\bibliography{references}
\end{document}